\documentclass[reqno]{amsart}

\usepackage[utf8]{inputenc}
\usepackage[T1]{fontenc}

\usepackage[foot]{amsaddr}
\usepackage{amsmath, amssymb, amsfonts}
\usepackage{mathrsfs}

\usepackage[a4paper,margin=1.2in]{geometry}
\usepackage[english]{babel}
\usepackage{multirow}

\usepackage{accents}

\usepackage{mathdots}
\usepackage{dynkin-diagrams}

\usepackage{todonotes}

\usepackage{tikz}
\usepackage{tikz-cd}
\usetikzlibrary{calc}
\usepackage{color, mathtools,epsfig, graphicx}
\usetikzlibrary{positioning}
\usetikzlibrary{arrows.meta}

\usepackage[hidelinks]{hyperref}
\usepackage{amsthm}

\usepackage[noabbrev]{cleveref}
\AddToHook{cmd/appendix/before}{\crefalias{section}{appendix}}
\AddToHook{cmd/notation/before}{\crefalias{theorem}{notation}}

\newtheorem{theorem}{Theorem}[section]

\newtheorem{lemma}[theorem]{Lemma}

\newtheorem{definition}[theorem]{Definition}
\newtheorem{proposition}[theorem]{Proposition}

\newtheorem{remark}[theorem]{Remark}
\newtheorem{corollary}[theorem]{Corollary}

\newtheorem{notation}[theorem]{Notation}
\newtheorem{convention}[theorem]{Convention}

\numberwithin{equation}{section}

\newcommand{\BA}{\mathbb{A}}
\newcommand{\BC}{\mathbb{C}}

\newcommand{\BZ}{\mathbb{Z}}
\newcommand{\BP}{\mathbb{P}}

\newcommand{\p}{\mathbb{P}}

\newcommand{\Pic}{\operatorname{Pic}}

\newcommand{\Bl}{\operatorname{Bl}}

\newlength{\ddarrowlen}

\newcommand{\dotdashrightarrow}[1][]{%
  \settowidth{\ddarrowlen}{$\scriptstyle #1$}%
  \ifdim\ddarrowlen<.6cm
    \setlength{\ddarrowlen}{.6cm}%
  \fi
  \mathrel{%
    \tikz[baseline=-0.6ex]{
      \draw[-{Stealth},
        dash pattern=on 4pt off 2pt on 1pt off 2pt]
        (0,0) -- (\ddarrowlen+3mm,0)
        node[midway,above] {$\scriptstyle #1$};
    }%
  }%
}

\begin{document}

\title[Staircase reductions of the discrete KdV equation as pseudo-automorphisms]{Staircase reductions of the discrete KdV equation as pseudo-automorphisms in arbitrarily high dimension}

\author{Anton Dzhamay$^{1}$}

\address{$^1$Beijing Institute of Mathematical Sciences and Applications (BIMSA), No.~544, Hefangkou Village Huaibei Town, Huairou District, Beijing 101408, China}

\email{adzham@bimsa.cn}

\author{Alexander Stokes$^{2}$}

\address{$^2$Waseda Institute for Advanced Study, Waseda University, 1--21--1 Nishi-Waseda, Shinjuku-ku, Tokyo 169-0051, Japan.}
\email{stokes@aoni.waseda.jp} 

\author{Ralph Willox$^{3}$}

\address{$^3$Graduate School of Mathematical Sciences, The University of Tokyo, 3--8--1 Komaba, Meguro-ku, Tokyo 153-8914, Japan}

\email{willox@ms.u-tokyo.ac.jp}

\begin{abstract}
    We study a birational self-map of $(\BP^1)^{\times (s+1)}$ obtained from the discrete Korteweg-de Vries equation through the $(1,s)$-staircase reduction, for arbitrarily large $s\geq 2$.
    We show that this map admits a modification to a pseudo-automorphism of a complex rational variety $X$ obtained by a sequence of blowups along smooth centres of codimensions 2 and 3 for all $s\geq2$.
    Using this, we give a proof that the degree growth of the map is quadratic.
    In addition, we show that the $s=2$ case is related to a particular instance of the three-dimensional generalisation of QRT mappings, proposed by Alonso, Suris and Wei, and we also relate the cases of arbitrary $s\geq2$ to instances of the analogues of QRT maps defined in arbitrarily high dimension by Tsuda.
\end{abstract}

\maketitle

 \section{Introduction}
\label{sec:intro}

The Korteweg-de Vries equation is the prototypical example of a nonlinear partial differential equation integrable through inverse scattering methods and admitting soliton solutions.
The discrete Korteweg-de Vries (dKdV) equation \cite{Hir1977,Nij1995} is a discrete analogue of this and serves a similar role as a fundamental example in the theory of discrete integrable systems.
We consider the dKdV equation in the form of the partial difference equation 
\begin{equation} \label{eq:dKdV}
    u_{n+1}^{m+1} - u_n^m = \frac{a}{u^{m+1}_{n}} - \frac{a}{u_{n+1}^{m}}, \qquad (m,n)\in\BZ^2, \quad a\in\BC^*,
\end{equation}
for a $\BC$-valued unknown function $u_n^{m}$ on the $\BZ^2$-lattice. 
The parameter $a$ can be set to be $1$ without loss of generality via a rescaling of $u_{n}^{m}$ but we choose not to do this.

Let $(r,s)\in\BZ_{\neq 0}^2$. 
By the \emph{$(r,s)$-staircase reduction} of \cref{eq:dKdV}, we mean an ordinary difference equation governing solutions that satisfy the condition
\begin{equation} \label{eq:staircasereductioncondition}
    u^{m+r}_n = u^m_{n+s}, \qquad \forall (m,n)\in\BZ^2.
\end{equation}
The use of the term ``staircase'' stems from the fact that an initial value problem for the resulting ordinary difference equation corresponds to $(r,s)$-periodic initial data for the partial difference equation specified on a staircase-shaped subset of $\BZ^2$.

We will consider the $(1,s)$-staircase reduction of \cref{eq:dKdV}, which can be explicitly written as the ordinary difference equation
\begin{equation} \label{eq:reductionintro}
        u_{n+{s+1}} - u_n = \frac{a}{u_{n+s}} - \frac{a}{u_{n+1}},
    \end{equation} 
    for the sequence of values $(u_n^m)_{n\in \BZ}$ of a solution at a single $m\in \BZ$, and the $m$-dependence has therefore been suppressed from the notation. Discarding the trivial linear case $s=1$, we recast the difference equation \eqref{eq:reductionintro} as a birational self-map, $\varphi$, of $(\p^1)^{\times (s+1)}$, for general $s\geq2$,
\begin{equation} \label{eq:biratmapintro}
        \begin{aligned}
        \varphi: (\mathbb{\BP}^1)^{\times(s+1)}&\dashrightarrow (\mathbb{\BP}^1)^{\times(s+1)},\\
\left(
x_1,
x_2,
x_3,
\cdots,
x_{s},
x_{s+1}\right)
&\mapsto 
\left(
\frac{a}{x_1} - \frac{a}{x_{s}}+x_{s+1},
x_1,
x_2,
\cdots,
x_{s-1},
x_{s}
\right),
        \end{aligned}
    \end{equation}
which we specify in affine coordinates $x_1,\dots,x_{s+1}$ for the $\BP^1$ factors, corresponding to the $s+1$ values of the variable $u$ that are required to iterate \cref{eq:reductionintro}, 
\begin{equation}
    x_{\ell} = u_{n - \ell +1}, \quad \ell \in \{1,\dots, s+1\},
\end{equation}
such that the birational map \eqref{eq:biratmapintro} corresponds to $n\to n+1$.

In this paper, we construct a space of initial conditions in the pseudo-automorphism sense \cite{DO1988,Tak2004,BK2008} for the birational map \eqref{eq:biratmapintro}.
In other words, we show that it admits a modification to a pseudo-automorphism of a smooth rational variety $X$ of dimension $s+1$, which is obtained from $(\BP^1)^{\times(s+1)}$ by an appropriate sequence of blow-ups along smooth subvarieties.
As a corollary, we use the induced action on $H^2(X,\BZ)$ to prove that the degree growth of the map \eqref{eq:biratmapintro} is quadratic for all $s\geq2$.

The main motivation for adding staircase reductions of the dKdV equation to the list of examples of higher order maps for which spaces of initial conditions can be constructed in the pseudo-isomorphism sense, is twofold. 
Firstly, it demonstrates that while the construction for a given map has been shown to be feasible mainly up to dimension four, the framework is actually independent of dimension, once one goes beyond the surface case.
Secondly, many of the examples for which spaces of initial conditions have been established were carefully chosen, or one should say engineered, such that they would have spaces of initial conditions in the pseudo-isomorphism sense.
If the notion of regularisation as a pseudo-isomorphism is to serve as part of a general theory of spaces of initial conditions for maps in higher dimensions, then it should cover examples like staircase reductions of dKdV, which deserve to be regarded as integrable and are not a priori guaranteed to possess a space of initial conditions.

\subsection{Background}
\subsubsection{Spaces of initial conditions in the pseudo-isomorphism sense for higher-order maps} 
The notion of a space of initial conditions for an autonomous discrete dynamical system defined by a birational map in two dimensions involves its modification to an automorphism of a rational surface. 
In the non-autonomous case, where the system is defined by a sequence or family of birational maps, the notion of a space of initial conditions involves modification to a sequence of isomorphisms of a sequence of surfaces, or an automorphism of a family of surfaces, respectively.
For details of these constructions we refer to \cite{Sak2001,Tak2001, Mase2018,AGS2026}.

Modification of a birational map to a pseudo-automorphism (or sequences/families of pseudo-isomorphisms in the non-autonomous case) of a smooth rational variety $X$ has been used as a higher-dimensional generalisation of this, and in particular leads to an invertible induced action on $H^2(X,\BZ)$.
Examples for which such a construction has been successfully carried out include maps in dimension 4 obtained by coupling two copies of the autonomous version of a discrete Painlev\'e equation of surface/symmetry type $E_6^{(1)}/A_2^{(1)}$ \cite{CT2019} and $A_7^{(1)}/A_1^{(1)}$ \cite{STC2025} in the Sakai classification \cite{Sak2001}.
We remark that there are also examples of integrable maps that are defined starting from specially constructed rational varieties and pseudo-isomorphisms of them, e.g. in \cite{Tak2004, Tak2004E7E8, TT2009}, and also that B\"acklund transformations of higher-order analogues of Painlev\'e equations have been found to become pseudo-isomorphisms on the level of the space of initial conditions for the differential equations \cite{Tak2021,Tak2024}.
Also, it is possible to consider the weaker notion of algebraic stability in place of pseudo-isomorphism, as has been done for particular maps in \cite{CT2020,GG2024}. 
An algebraically stable modification of a map is sufficient to establish its degree growth, but modification to a pseudo-automorphism gives more detailed information on dynamical properties of a map for which this is possible.
We also note that constructions of pseudo-automorphic modifications of birational maps in higher dimensions have been carried out, in both integrable and non-integrable cases, outside of the context of discrete integrable systems, e.g. \cite{BK2004, BK2008, Bla2013, BK2014, BCK2014, PZ2014, BL2015, BDK2015}.

\subsubsection{Integrability of staircase reductions of the dKdV equation}
Staircase reductions of integrable lattice equations are one source of integrable ordinary difference equations, particularly QRT mappings and discrete Painlev\'e equations, analogous to reductions of soliton equations leading to integrable ODEs. 
These kinds of reductions, at least for particular choices of $(r,s)$, have been studied in the discrete integrable systems literature since at least the early 1990's \cite{Pap1990, Qui1991, GRP1991,Cap1991}.

The $(1,s)$-staircase reduction \eqref{eq:reductionintro} is known to be integrable in the Liouville sense, with conserved quantities derived using the Lax pair of \cref{eq:dKdV} \cite{Tran2009,vdK2010,Hon2013}, and a Poisson structure either inherited from a Lagrangian structure of the related potential dKdV (pdKdV) equation or coming from the cluster structure of its bilinear form \cite{Hon2013}. 
Note that the $(d-1,-1)$-reduction, in the terminology of \cite{Hon2013}, is equivalent to the $(r,s)$-reduction as defined above with $r=1,d=s+1$. 
Poisson structures for general coprime positive $(r,s)$-staircase
reductions, without a restriction on the parity of $r+s$, were
derived from a Lagrangian formulation in \cite{Tran2016}.
The construction from the cluster structure of the bilinear form was extended to general coprime $(r,s)$
in \cite{Hon2020}, where Liouville integrability was proved for coprime $r,s>0$ with $r+s$ is odd.

The degree growth rate and algebraic entropy \cite{BV1999} of \cref{eq:reductionintro} have also been studied.
This serves as a measure of growth of complexity under iteration of \cref{eq:reductionintro} recast as a birational self-map of a projective variety, e.g. as in \cref{eq:biratmapintro}.
In the approach of \cite{Rob2019}, the $(r,s)$-staircase reduction, with $r,s$ coprime, has quadratic degree growth and vanishing algebraic entropy, subject to an ``enabling conjecture''. 
We note that \cref{eq:reductionintro} can be obtained on the level of its bilinear form through a reduction of the discrete KP equation, and the results of \cite{Mas2016, masethesis} imply that its degree growth at the level of the bilinear equation is at most quadratic. 

\subsubsection{Relations to integrable maps for small $s$}   \label{subsec:relationstointegrablemaps}

The $s=2$ case gives a third-order equation
which can be rewritten as $I_{n+1}=I_n$, where 
$I_n := u_n+u_{n+1}+u_{n+2} - \frac{a}{u_{n+1}
}.$
Using the first integral $I_n=\lambda$ this third-order equation can thus be reduced to
\begin{equation} \label{eq:QRTintro1}
    u_{n+1} + u_n + u_{n-1} =  \frac{a}{u_n} +  \lambda.
\end{equation} 
With $\lambda\in \BC$ fixed in addition to $a$, this is an example from the family of Quispel-Roberts-Thompson (QRT) mappings \cite{QRT1,QRT2}, defined in terms of a pencil of biquadratic curves on $\p^1 \times \p^1$. (Strictly speaking this is a ``half-QRT map'' or ``QRT root'', see \Cref{rem:halfQRT} in the main text).
Note that in \cite{Hon2013}, the authors identified the corresponding biquadratic invariant as intersections of level sets $I_n=\lambda$ with those of a second invariant $J_n:=u_{n}(a +u_{n-1}u_{n+1})$.

The $s=3$ case gives a fourth order equation
which can be rewritten as $K_{n+2}=K_n$, where $K_n = u_{n}  +u_{n+2}-\frac{a}{u_{n+1}}.$
Integrating gives $K_{n}= c_1 + (-1)^{n+1}c_2$ for constants $c_1,c_2$, and reduces the fourth-order equation to 
\begin{equation} \label{eq:QRTintro2}
u_{n+1} + u_{n-1} - \frac{a}{u_n} = c_1+c_2 (-1)^n, \quad c_1,c_2\in\BC,
\end{equation}
which is a modification of another example of a QRT map to have periodic coefficients, cf. \cite{RGW2011}. The usual QRT is recovered when $c_2=0$.
The quantities $K_n$, for even and odd $n$, were observed in \cite{Hon2013} in relation to Casimirs with respect to one of the Poisson structures preserved by the fourth-order case of the reduction. In the same paper, equations of a similar nature to \eqref{eq:QRTintro2} (i.e. a QRT map generalised to have periodic $n$-dependence in coefficients) were derived from a staircase reduction of the potential dKdV (aka lattice pKdV) equation, see \cite[Sec. 5.2]{Hon2013}.

\subsubsection{Singularity structure}
The singularity structure, in the sense of singularity confinement \cite{GRP1991}, of \cref{eq:reductionintro} was worked out in \cite{Um2020}.
On the level of the map $\varphi$ \eqref{eq:biratmapintro}, the analysis is done by first identifying all irreducible hypersurfaces $D \subset (\BP^1)^{\times (s+1)}$ whose images under the pushforward $\varphi_*$ of the map or that of its inverse, $\varphi^{-1}_*$, are of codimension greater than one, i.e. that constitute divisorial contractions. Singularity confinement, as a property of the map, means that, after any such divisorial contraction, there is $k\in\BZ_{\geq2}$ such that $(\varphi^k)_*(D)$ is again a hypersurface, and similarly for $\varphi^{-1}$.
In practice, this is often verified on the level of difference equations by inserting a parameter $\varepsilon$ into initial conditions, corresponding to a formal perturbation of $D$, and iterating the discrete dynamics on iterates $u_n$ as formal series in $\varepsilon$.
The singularity structure of the map from the $(1,s)$-staircase reduction of dKdV will be given explicitly in \Cref{sec:pseudo-automorphisms2} for $s=2$ then in  \Cref{sec:pseudo-automorphismsgeq3} for arbitrary $s$, when we construct its modification to a pseudo-automorphism.

In the two-dimensional case, the singularity confinement property can be shown to provide a guarantee of regularisability as an isomorphism through the framework, due to Diller-Favre \cite{DF2001} for constructing algebraically stable modifications of bimeromorphic self-maps of complex surfaces.
There is no corresponding guarantee in higher dimensions, but one can regard singularity confinement as at least a strong indication of regularisability in the pseudo-automorphism sense.

\subsection{Summary of results}

We begin in \Cref{sec:relationtoQRT} by giving a geometric description of the reductions to integrable maps of the cases $s=2,3$ described in \Cref{subsec:relationstointegrablemaps}. 
In order to do this, we start by identifying two pencils of hypersurfaces preserved by the birational map for general $s$.
In the case $s=2$, these are used to show that the corresponding third-order map fits within the construction of 3D versions of QRT maps given by Alonso-Suris-Wei in \cite{ASW2023} (\Cref{prop:3DQRT}).
In the $s=3$ case, the reduction to the QRT map with periodic coefficients \eqref{eq:QRTintro2} is also interpreted in terms of two pencils of hypersurfaces, which are interchanged by the map.
For general $s$, we show that on the level sets of one first integral the map induces a special case of the higher-dimensional analogues of QRT maps proposed by Tsuda in \cite{Tsu2004}, which are defined in terms of a pencil of multidegree $(2,2,\dots,2)$-hypersurfaces in $(\BP^1)^{\times N}$ (\Cref{prop:TsudaQRTgenerals}).

In \Cref{sec:pseudo-automorphisms2} we then move on to the regularisation of the maps in \eqref{eq:biratmapintro} as pseudo-automorphisms, first considering the case $s=2$, which corresponds to a birational map in dimension three.
We construct a rational 3-fold from $(\BP^1)^{\times 3}$ through a sequence of 17 blowups along centres which are either points or smooth curves, and show that the map induces a pseudo-automorphism of this (\Cref{prop:pseudoautomorphismq2}).
In the process, we establish notations and illustrate computational methods that will be used in the case of general $s$.

In \Cref{sec:pseudo-automorphismsgeq3}, we construct a rational variety $X$ of dimension $s+1$ through a sequence of $7s+3$ blowups from $(\BP^1)^{\times (s+1)}$ along smooth centres of codimensions 2 and 3, and show that the birational map $\varphi$ in \cref{eq:biratmapintro} induces a pseudo-automorphism of $X$ (\Cref{prop:pseudoautomorphism}). 
We compute the induced action  on $H^2(X,\BZ)$ and, as a corollary, show that the degree growth of the $(1,s)$-staircase reduction of the dKdV equation in \cref{eq:reductionintro} is quadratic for arbitrary $s\geq 2$.

\section{Relations to QRT maps}
\label{sec:relationtoQRT}

Recall from \Cref{subsec:relationstointegrablemaps} that  the $s=2$ case of the $(1,s)$-staircase reduction \eqref{eq:reductionintro} 
can be reduced  using the conserved quantity $u_{n-1}+u_n+u_{n+1}-\frac{a}{u_n}$ to the QRT map 
\begin{equation} \label{eq:QRT1scalar}
    u_{n+1} + u_n + u_{n-1} =  \frac{a}{u_n} +  \lambda,
\end{equation} 
which has the biquadratic invariant
\begin{equation} \label{eq:QRTinvariantscalar1}
    a (u_{n-1}+ u_n)+\lambda u_{n-1} u_{n} -u_{n-1}^2 u_n- u_{n-1} u_{n}^2.
\end{equation}
On the other hand, a second conserved quantity
$u_{n} \left(u_{n+1} u_{n-1} + a \right)$  allows the third-order equation to be reduced in another way, to another QRT map
\begin{equation} \label{eq:QRT2scalar}
    u_{n+1} u_{n-1} =  \frac{ \mu }{u_n} - a ,
\end{equation}
which has the invariant 
\begin{equation} \label{eq:QRTinvariantscalar2}
    \frac{\mu - a(u_{n-1}+u_{n}) + u_{n-1}^2 u_n + u_{n-1}u_n^2}{u_{n-1}u_{n}}.
\end{equation}
The two conserved quantities that allow for these reductions generalise to the case of general $s$, and can be related to some of the integrals and Casimirs computed explicitly in \cite{Hon2013}, see also \cite{Xen2018} for the two conserved quantities appearing explicitly in the forms below.
They will be used in what follows, so we collect them here.
    
    The $(1,s)$-staircase reduction of the dKdV admits the conserved quantities 
    \begin{equation} \label{eq:twoconservedquantitiesgeneral}
    I_n=\sum_{k=0}^{s} u_{n+k} -  \sum_{\ell=1}^{s-1}\frac{a}{u_{n+\ell}}, \qquad \text{ and } \qquad J_n=\left( u_{n} u_{n+s}+a\right) \prod_{j=1}^{s-1} u_{n+j},
    \end{equation}
    i.e. $I_{n+1}=I_n$ and $J_{n+1}=J_n$ along solutions of \cref{eq:reductionintro}.
    For odd $s$, $s=2 t+1$, we further have the quantity
    \begin{equation}
        K_n = \sum_{k=0}^{t} u_{n+2k} -  \sum_{\ell=1}^{t}\frac{a}{u_{n+2\ell-1}}
    \end{equation}
    which is $2$-periodic on solutions of \cref{eq:reductionintro},   $K_{n+2}=K_n$, and generates the invariant $I_n$ as $I_n=K_{n}+K_{n+1}$.

\subsection{Case $s=2$ as a 3D QRT map}

We consider the reductions of the $(1,2)$-staircase reduction to the QRT maps \eqref{eq:QRT1scalar} and \eqref{eq:QRT2scalar} in terms of the $s=2$ case of the birational map \eqref{eq:biratmapintro}, namely 
\begin{equation} \label{eq:biratmapautos2}
        \begin{aligned}
        \varphi : \mathbb{P}^1 \times \p^1 \times \p^1 &\dashrightarrow \mathbb{P}^1 \times \p^1 \times \p^1 ,\\
         \left(
\begin{array}{c}
x_1\\
x_2\\
x_3
\end{array}\right)
&\mapsto 
\left(
\begin{array}{c}
x_{3} + \frac{a}{x_1} - \frac{a}{x_{2}}\\
x_1\\
x_2
\end{array}\right).
        \end{aligned}
    \end{equation}
The conserved quantities in \cref{eq:twoconservedquantitiesgeneral} correspond to the two pencils of hypersurfaces 
\begin{equation}
    \left\{ S_{\lambda} = \{ x_1+x_2+x_3 - \tfrac{a}{x_2
} = \lambda \} \subset (\p^1)^{\times 3} ~|~ \lambda = [\lambda_0:\lambda_1] \in  \BP^1\right\},
\end{equation}
and 
\begin{equation}
\left\{  M_{\mu} = \{ x_1 x_2 x_3 + a x_2 = \mu \} \subset (\p^1)^{\times 3} ~|~ \mu = [\mu_0:\mu_1] \in \BP^1 \right\},
\end{equation}
each preserved fibre-wise by $\varphi$.

Birationally parametrising $S_{\lambda}$ via 
\begin{equation}
\iota_{\lambda} : \p^1 \times\p^1 \dashrightarrow S_{\lambda}\subset (\p^1)^{\times 3}, \quad
(y_1,y_2) \mapsto \left(y_1,y_2, \lambda -y_1-y_2+\tfrac{a}{y_2} \right),
\end{equation}
the restriction of $\varphi$ to $S_{\lambda}$ is given by
\begin{equation}
\iota_{\lambda}^{-1} \circ \varphi|_{S_{\lambda}}\circ \iota_{\lambda} : \p^1 \times \p^1 \dashrightarrow \p^1 \times \p^1, \quad 
(y_1,y_2) \mapsto \left(\lambda + \tfrac{a}{y_1}-y_1-y_2, y_1\right), 
\end{equation}
which is the QRT map corresponding to \cref{eq:QRT1scalar}.
The biquadratic invariant \eqref{eq:QRTinvariantscalar1} of this map corresponds to a pencil of biquadratic curves on $\p^1\times\p^1$ coming from the other pencil $M$:
\begin{equation}
    \iota_{\lambda}^{-1}( S_{\lambda} \cap M_{\mu}) = \left\{ a (y_1+ y_2)+\lambda y_1 y_2 -y_1^2 y_2- y_1 y_2^2  = \mu \right\} \subset \p^1 \times\p^1.
\end{equation}

 Similarly, parametrising the hypersurface $M_{\mu}$ via 
\begin{equation}
\kappa_{\mu} : \p^1 \times\p^1 \dashrightarrow M_{\mu}\subset (\p^1)^{\times 3}, \quad
(z_1,z_2) \mapsto \left(z_1,z_2, \frac{\mu- a z_2}{z_1z_2}\right),
\end{equation}
the restriction of $\varphi$ to $M_{\mu}$ gives the QRT map 
\begin{equation}
\kappa_{\mu}^{-1} \circ \varphi|_{M_{\mu}}\circ \kappa_{\mu} : \p^1 \times \p^1 \dashrightarrow \p^1 \times \p^1, \quad 
(z_1,z_2) \mapsto \left( \frac{\mu- a z_1}{z_1z_2}, z_1\right).
\end{equation}
Again the pencil of biquadratic curves on $\p^1\times\p^1$ preserved by the QRT map comes from the intersection of pencils of surfaces:
\begin{equation}
    \kappa_{\mu}^{-1}( S_{\lambda} \cap M_{\mu}) = \left\{ \frac{\mu}{z_1z_2} - \frac{a }{z_1}-\frac{a}{z_2}+z_1+z_2  = \lambda \right\} \subset \p^1 \times\p^1.
\end{equation}
\begin{remark} \label{rem:halfQRT}
Strictly speaking, the QRT maps \eqref{eq:QRT1scalar} and \eqref{eq:QRT2scalar} are ``half'' QRT maps, also known as ``QRT roots'', defined when the pencil of biquadratic curves is symmetric with respect to swapping the two coordinates.
While the QRT map is defined as the composition of the Vieta involutions with respect to the two variables, corresponding to vertical and horizontal switches with respect to the pencil, the half-QRT is the composition of one involution with the swapping of coordinates.
Composing a half-QRT map with itself gives a corresponding QRT map.
\end{remark}

The definition of a 3D analogue of QRT maps made in \cite{ASW2023} makes use of a pair of pencils of quadrics in $\p^3$.
One of these plays the role of a ``canvas'', see \cite{Alo2026}, with QRT maps induced on each of its fibres, given by involutions with respect to a pencil of curves that come from intersections of the canvas and the other pencil.

The observations above are reminiscent of this, and we have the following.

\begin{proposition} \label{prop:3DQRT}
    The birational map \eqref{eq:biratmapautos2} from the $(1,2)$-staircase reduction of the dKdV equation is birationally conjugate under 
    \begin{equation}
        \Omega : (\p^1)^{\times 3} \dashrightarrow \p^3, \quad
        (x_1,x_2,x_3) \mapsto [1:x_1 - x_2 - a^{-1} x_1x_2x_3:x_2:x_1x_2].
    \end{equation} to an instance of a (half) 3D QRT map as defined in \cite{ASW2023}.
\end{proposition}

\begin{proof}

Consider $\p^3$ with homogeneous coordinates $[Z_0:Z_1:Z_2:Z_3]$. 
The map $\varphi$ in \cref{eq:biratmapautos2} conjugates under $\Omega$ to
    \begin{equation}
    \begin{aligned}
       \Phi :=\Omega \circ \varphi\circ \Omega^{-1}  : \p^3 &\dashrightarrow \p^3, \\
        [Z_0:Z_1:Z_2:Z_3] &\mapsto [  Z_0 Z_2 Z_3 : Z_1Z_2Z_3 - a Z_0Z_1Z_2 - Z_0 Z_3^2 :  Z_0 Z_3^2 : -a Z_0Z_1Z_3].
    \end{aligned}
\end{equation}
From $S_{\lambda},M_{\mu} \subset (\p^1)^{\times 3} $, we form a net of hypersurfaces 
$$ R_{[\alpha:\beta:\gamma]}  = \{ \alpha - \beta ( x_1+x_2+x_3 - \tfrac{a}{x_2}) - \gamma  ( x_1x_2x_3+ax_2)= 0  \} \subset (\p^1)^{\times 3},$$
for $[\alpha:\beta:\gamma]\in\p^2$, so $S_{[\lambda_0:\lambda_1]} = R_{[\lambda_0:\lambda_1:0]}$ and $M_{[\mu_0:\mu_1]}=R_{[\mu_0:0:\mu_1]}$. 
We define two pencils of quadrics
\begin{equation}
\begin{gathered}
    \{\mathcal{Q}_{\mu}\}_{\mu\in\p^1} := \left\{ \mathcal{Q}_{\mu} = \Omega( R_{[\mu_0:0:\mu_1]}) =\{ Q_{\mu} = Q_0\mu_0 - Q_{\infty} \mu_1 =0\} \subset \p^3 ~|~ \mu = [\mu_0:\mu_1] \in \p^1 \right\}, \\
        \text{ where } \quad Q_0 = Z_0Z_2,\quad
        Q_{\infty} = a Z_0Z_3 - a Z_1Z_2,
    \end{gathered}
\end{equation}
and
\begin{equation}
    \begin{gathered}
        \{\mathcal{P}_{\nu}\}_{\nu\in\p^1} :=\left\{ \mathcal{P}_{\nu} = \Omega(R_{[\nu_0:\nu_1:-a^{-1}\nu_1]}) = \{ P_{\nu} = P_0 \nu_0 - P_{\infty} \nu_1 = 0 \} \subset \p^3 ~|~ \nu = [\nu_0:\nu_1] \in \p^1 \right\},\\
            \text{ where } \quad P_0 = Z_0Z_3, \quad 
            P_{\infty} = (Z_3- a Z_0) (Z_1+ Z_2).
    \end{gathered}
\end{equation}
In terms of the invariants $I$ and $J$, the pencil parameters are given by 
\[
    \mu=[J:1],
    \qquad
    \nu=[I-a^{-1}J:1].
\]
We associate matrices to the quadrics
$\mathcal{Q}_{\mu},\mathcal{P}_{\nu}$ via their defining
quadratic forms $Q_{\mu},P_{\nu}$, respectively, using the
convention that a quadratic form $R$ corresponds to the
$4\times 4$ symmetric matrix $\operatorname{M}_{R}$ according
to $R=\tfrac{1}{2}Z^T\operatorname{M}_{R}Z$, where
$Z=(Z_0,Z_1,Z_2,Z_3)^T$.
These matrices are
\[
\operatorname{M}_{Q_{\mu}}=
\left(
\begin{array}{cccc}
 0 & 0 & \mu_0 & -a\mu_1 \\
 0 & 0 & a\mu_1 & 0 \\
 \mu_0 & a\mu_1 & 0 & 0 \\
 -a\mu_1 & 0 & 0 & 0
\end{array}
\right),
\qquad
\det\operatorname{M}_{Q_{\mu}}=a^4\mu_1^4,
\]
and
\[
\operatorname{M}_{P_{\nu}}=
\left(
\begin{array}{cccc}
 0 & a\nu_1 & a\nu_1 & \nu_0 \\
 a\nu_1 & 0 & 0 & -\nu_1 \\
 a\nu_1 & 0 & 0 & -\nu_1 \\
 \nu_0 & -\nu_1 & -\nu_1 & 0
\end{array}
\right),
\qquad
\det\operatorname{M}_{P_{\nu}}=0,
\]
respectively.
Accordingly, the quadric $\mathcal{P}_{\nu}$ is singular for all $\nu\in\p^1$, so does not admit the isomorphism to $\p^1 \times\p^1$ or rulings required to define a 3D QRT map using this as the ``canvas'' pencil.
 However, $\mathcal{Q}_{\mu}$ is nondegenerate except for when $\mu=[1:0]$, so can be used as the canvas. 
Let $\mu=[\mu_0:\mu_1]\in\p^1$ with $\mu_1\ne0$.
Through a generic point
\[
    Z^*=[Z_0^*:Z_1^*:Z_2^*:Z_3^*]\in\mathcal{Q}_{\mu},
\]
the two straight line generators of $\mathcal{Q}_{\mu}$ are
\begin{align*}
    \ell_1(Z^*)
    &=
    \left\{
        [s_0Z_0^*:s_0Z_1^*:s_1Z_2^*:s_1Z_3^*]
        \ \middle|\ [s_0:s_1]\in\p^1
    \right\},\\
    \ell_2(Z^*)
    &=
    \left\{
        [t_0Z_0^*:t_0Z_1^*+t_1Z_0^*:t_0Z_2^*:t_0Z_3^*+t_1Z_2^*]
        \ \middle|\ [t_0:t_1]\in\p^1
    \right\},
\end{align*}
and we have the parametrisation 
\begin{equation} \label{eq:rulingparametrisation}
    \begin{aligned}
    r_{\mu} : \p^1\times\p^1 &\rightarrow \mathcal{Q}_{\mu}, \\
   \left([1:u],[1:v]\right) &\mapsto  \left[
        1:
        u-\frac{\mu_0}{a\mu_1}:
        v:
        uv
    \right].
    \end{aligned}
\end{equation}
The involutions defined with respect to these rulings and the
pencils of curves on $\mathcal{Q}_{\mu}$ induced by intersections
with members of $\{\mathcal{P}_{\nu}\}_{\nu\in\p^1}$ are given by
\begin{equation}
    \begin{aligned}
        i_1:\p^3&\dashrightarrow\p^3,\\
        [Z_0:Z_1:Z_2:Z_3]
        &\mapsto
        [i_1(Z_0):i_1(Z_1):i_1(Z_2):i_1(Z_3)],
    \end{aligned}
\end{equation}
where
\[
    i_1(Z_0) =Z_0Z_2Z_3, \quad 
    i_1(Z_1) =Z_1Z_2Z_3,\quad
    i_1(Z_2) =-aZ_0Z_1Z_2,\quad 
    i_1(Z_3)=-aZ_0Z_1Z_3,
\]
and
\begin{equation}
    \begin{aligned}
        i_2:\p^3&\dashrightarrow\p^3,\\
        [Z_0:Z_1:Z_2:Z_3]
        &\mapsto
        [i_2(Z_0):i_2(Z_1):i_2(Z_2):i_2(Z_3)],
    \end{aligned}
\end{equation}
where
\begin{align*}
    i_2(Z_0)
    &=Z_0Z_2Z_3,\qquad 
    i_2(Z_1)
    =aZ_0\bigl(Z_0Z_3-Z_1Z_2-Z_2^2\bigr)
      -Z_3\bigl(Z_0Z_3-Z_1Z_2\bigr),\\
    i_2(Z_2)
    &=Z_2^2Z_3,\qquad \quad
    i_2(Z_3)
    =aZ_2\bigl(Z_0Z_3-Z_1Z_2-Z_2^2\bigr).
\end{align*}
In the ruling parametrisation \eqref{eq:rulingparametrisation} of $\mathcal{Q}_{\mu}$ they induce the birational maps 
\begin{equation}
\begin{aligned}
    r_{\mu}^{-1}\circ i_1\circ r_{\mu}:(u,v)
    &\mapsto
    \left(u,\frac{\mu_0-a\mu_1u}{\mu_1uv}\right),\\
    r_{\mu}^{-1}\circ i_2\circ r_{\mu}:(u,v)
    &\mapsto
    \left(\frac{\mu_0-a\mu_1v}{\mu_1uv},v\right).
\end{aligned}
\end{equation}
and on $(\p^1)^{\times 3}$ they conjugate under $\Omega$ as:
\begin{equation}
\begin{aligned}
        \Omega^{-1} \circ i_1 \circ \Omega : (x_1,x_2,x_3) & \mapsto \left(x_1, \,\frac{a}{x_1}-\frac{a}{x_2}+x_3, \,x_2 - \tfrac{a}{x_1}+ \frac{a}{\frac{a}{x_1}-\tfrac{a}{x_2}+x_3} \right), \\
        \Omega^{-1} \circ i_2 \circ \Omega : (x_1,x_2,x_3) 
        &\mapsto (x_3,x_2,x_1).
\end{aligned}
\end{equation}
Comparing $\Phi$ and $i_1,i_2$, we see that
\[
    \Phi^2
    =
    \Omega\circ\varphi^2\circ\Omega^{-1}
    =
    i_2\circ i_1.
\]
and $\Phi=\sigma\circ i_1=i_2\circ\sigma$, where
\begin{equation}
    \begin{aligned}
        \sigma&:\p^3\dashrightarrow\p^3,\qquad
        [Z_0:Z_1:Z_2:Z_3]
        \mapsto
        [Z_0Z_2:
         Z_1Z_2+Z_2^2-Z_0Z_3:
         Z_0Z_3:
         Z_2Z_3],\\
        \Omega^{-1}\circ\sigma\circ\Omega&:
        (\p^1)^{\times3}
        \dashrightarrow(\p^1)^{\times3},\qquad
        (x_1,x_2,x_3)
        \mapsto
        \left(
            x_2,x_1,
            x_3+\frac{a}{x_1}-\frac{a}{x_2}
        \right).
    \end{aligned}
\end{equation}
This $\sigma$ is an involution which interchanges the two families of
rulings, so $\sigma\circ i_1\circ\sigma=i_2$, and in the parametrisation \eqref{eq:rulingparametrisation} induces the coordinate switch $(u,v)\mapsto (v,u)$.
Therefore, $\Phi^2$ is the 3D QRT map constructed as in \cite{ASW2023} from the pencils $\{\mathcal{Q}_{\mu}\}_{\mu\in\p^1}$ and $\{\mathcal{P}_{\nu}\}_{\nu\in\p^1}$, and $\Phi$ can be regarded as its QRT root / half-QRT map.

\end{proof}

\subsection{Case $s=3$ leading to QRT with periodic coefficients}

We now consider the fourth-order mapping from the $(1,3)$-staircase reduction. 
In what follows, we recycle the notation used above for the pencils of hypersurfaces and their parametrisations.
Consider the $s=3$ case of the birational map \eqref{eq:biratmapintro}:
\begin{equation} \label{eq:biratmapautoq3}
        \begin{aligned}
        \varphi : (\mathbb{P}^1)^{\times4}  &\dashrightarrow (\mathbb{P}^1)^{\times4} ,\\
         \left(
\begin{array}{c}
x_1\\
x_2\\
x_3 \\
x_4
\end{array}\right)
&\mapsto 
\left(
\begin{array}{c}
x_{4} + \frac{a}{x_1} - \frac{a}{x_{3}}\\
x_1\\
x_2\\
x_3
\end{array}\right).
        \end{aligned}
    \end{equation}
The reduction to the equation \eqref{eq:QRTintro2}, which has periodic coefficients, can be understood geometrically as follows.
Starting with the map \eqref{eq:biratmapautoq3} on $(\BP^1)^{\times4}$, define the two pencils of hypersurfaces
\begin{equation}
\begin{aligned}
    &\left\{ A_{\alpha} = \{ x_1 +x_3 - \tfrac{a}{x_2} = \alpha \} ~|~ \alpha\in\p^1 \right\}, \\
    &\left\{ B_{\beta} = \{ x_2 +x_4 - \tfrac{a}{x_3} = \beta \} ~|~ \beta\in\p^1 \right\}.
\end{aligned}
\end{equation}
These are interchanged by $\varphi$, with $\varphi_*(A_{\alpha})=B_{\alpha}$ and $\varphi_*(B_{\beta})=A_{\beta}$ as divisors.

Parametrising the intersections of members of the two pencils according to 
\begin{equation}
\begin{aligned}
    \sigma_{\alpha,\beta} : \p^1 \times\p^1 &\dashrightarrow A_{\alpha} \cap B_{\beta} \subset (\p^1)^{\times 4}, \\ 
    (z_1,z_2) &\mapsto \left(\alpha + \frac{a}{z_1} - z_2, z_1, z_2, \beta +\frac{a}{z_2}- z_1  \right),
\end{aligned}
\end{equation}
the restriction of $\varphi$ to $A_{\alpha}\cap B_{\beta}$ induces 
the following birational maps of $\p^1\times\p^1$
\begin{equation}
\begin{aligned}
    \Psi_{\alpha,\beta} : \p^1\times\p^1 &\dashrightarrow \p^1 \times \p^1,\\
    (z_1,z_2) &\mapsto (\alpha + \tfrac{a}{z_1}-z_2, z_1), 
\end{aligned}
\qquad 
\begin{aligned}
    \Psi_{\beta,\alpha} : \p^1\times\p^1 &\dashrightarrow \p^1 \times \p^1,\\
    (z_1,z_2) &\mapsto (\beta + \tfrac{a}{z_1}-z_2, z_1), 
\end{aligned}
\end{equation}
as defined by the diagrams
\[
\begin{tikzcd}
    \p^1 \times \p^1 \arrow[r, dashed, "\Psi_{\alpha,\beta}"] \arrow[d, dashed, "\sigma_{\alpha,\beta}"] & \p^1 \times \p^1 \arrow[d, dashed, "\sigma_{\beta,\alpha}"]\\
    A_{\alpha} \cap B_{\beta} \arrow[r, dashed, "\varphi|_{A_{\alpha}\cap B_{\beta}}"] & A_{\beta} \cap B_{\alpha}
\end{tikzcd}
\qquad
\begin{tikzcd}
    \p^1 \times \p^1 \arrow[r, dashed, "\Psi_{\beta,\alpha}"] \arrow[d, dashed, "\sigma_{\beta,\alpha}"] & \p^1 \times \p^1 \arrow[d, dashed, "\sigma_{\alpha,\beta}"]\\
    A_{\beta} \cap B_{\alpha} \arrow[r, dashed, "\varphi|_{A_{\beta}\cap B_{\alpha}}"] & A_{\alpha} \cap B_{\beta}
\end{tikzcd} .
\]
The maps $\Psi_{\alpha,\beta}$ and $\Psi_{\beta,\alpha}$ can be thought of as the $n$ even and $n$ odd cases of the ($n$-dependent) map corresponding to \cref{eq:QRTintro2}. 
The other pencil 
\[M_{\mu} = \{ x_2x_3(a+x_1x_4)=\mu\} \subset (\p^1)^{\times 4}\]
provides the associated (alternating) pencil of biquadratic curves 
\begin{equation} \label{eq:pencilalphabeta}
    \sigma_{\alpha,\beta}^{-1} (A_{\alpha} \cap B_{\beta}\cap M_{\mu}) = \left\{  z_1^2z_2^2-\alpha z_1^2z_2 - \beta z_1z_2^2 - a z_1 z_2 + (a+\alpha z_1)(a+\beta z_2)=\mu\right\} \subset \p^1\times\p^1.  
\end{equation}
Note that the intersections $A_{\alpha}\cap B_{\beta}$ are preserved by  $\varphi^2$, and in the parametrisation $\varphi^2$ induces the QRT map defined by the pencil \eqref{eq:pencilalphabeta}:
\begin{equation}
\begin{aligned}
    \Psi_{\beta,\alpha} \circ \Psi_{\alpha,\beta} : \p^1 \times \p^1 &\dashrightarrow \p^1 \times \p^1, \\
    (z_1,z_2) &\mapsto \left(\beta - z_1 + \frac{a}{\alpha +\tfrac{a}{z_1}-z_2 }, \alpha + \tfrac{a}{z_1} - z_2 \right).
 \end{aligned}   
\end{equation}

\subsection{Higher-dimensional QRT analogues on invariant hypersurfaces for general $s$}

In addition to the $s=2$ case being related to an instance of the Alonso-Suris-Wei generalisation of QRT maps in dimension $3$, the cases of arbitrary $s\geq 3$ are related to instances of the higher analogues of QRT maps proposed by Tsuda \cite{Tsu2004}. 
These higher-dimensional QRT analogues appear as induced maps on level sets of one of the first integrals in \eqref{eq:twoconservedquantitiesgeneral}, with the other first integral providing the pencil of hypersurfaces of multi-degree $(2,2,\dots,2)$ in terms of which the higher QRT is defined \cite[Sec. 4]{Tsu2004} (see also \cite{CS2001} for a similar construction in dimension 4).
In this subsection, we again recycle notation  for the pencils of hypersurfaces and their parametrisations.

The two conserved quantities in \cref{eq:twoconservedquantitiesgeneral} correspond to the pencils of hypersurfaces
\begin{equation} 
\begin{aligned}
     &\left\{ S_{\lambda} = \{x_1 + \dots + x_{s+1} - \tfrac{a}{x_2} - \dots - \tfrac{a}{x_s} =\lambda \} \subset (\p^1)^{\times (s+1)}  ~|~ \lambda\in\BP^1\right\},\\
&\left\{ M_{\mu} = \{x_2\cdots x_{s}\left(a+ x_1 x_{s+1}\right) = \mu \} \subset (\p^1)^{\times (s+1)}  ~|~ \mu\in\BP^1\right\}.
\end{aligned}
\end{equation}
Birationally parametrising $S_{\lambda}$ via 
\begin{equation}
\iota_{\lambda} : (\p^1)^{\times s} \dashrightarrow S_{\lambda},  \quad (y_1,\dots,y_s) \mapsto \left(y_1,\dots,y_s,\lambda - y_1-\dots-y_s + \tfrac{a}{y_2}+\cdots+\tfrac{a}{y_s} \right),
\end{equation}
the restriction of $\varphi$ to $S_{\lambda}$ induces 
\begin{equation} \label{eq:arbsintegratedonce}
\psi_{\lambda} : (\p^1)^{\times s}  \dashrightarrow (\p^1)^{\times s}, \quad 
(y_1,y_2,\dots,y_s) \mapsto \left(\lambda -y_1-\cdots-y_s + \tfrac{a}{y_1}+\cdots+\tfrac{a}{y_{s-1}}, y_1, y_2,\dots, y_{s-1}\right).
\end{equation}
The pencil of invariant hypersurfaces in $S_{\lambda}$ induced by the pencil $\{M_{\mu} ~|~\mu\in\p^1\}$ is 
\begin{equation} \label{eq:pencilofsurfacesTsuda}
     \left\{ \iota_{\lambda}^{-1}(S_{\lambda}\cap M_{\mu}) = \left\{  \left(\prod_{i=2}^{s} y_i\right) \left[  a + y_1\left(\lambda - \sum_{j=1}^{s} y_j\right)  \right] + a \sum_{k=2}^s \frac{\prod_{i=1}^{s} y_i}{y_k}  = \mu \right\}\subset (\p^1)^{\times s} ~|~ \mu \in \p^1\right\}.
\end{equation}
The hypersurfaces $\iota_{\lambda}^{-1}(S_{\lambda}\cap M_{\mu})$ in \cref{eq:pencilofsurfacesTsuda} 
are of multi-degree $(2,2,\dots,2)$, so fit within the class used in \cite{Tsu2004} to define higher-dimensional analogues of QRT maps.
We place the map $\psi_{\lambda}$ in this framework in the following proposition.

\begin{proposition} \label{prop:TsudaQRTgenerals}
    For any $s\geq2$, the map $\psi_{\lambda}$ induced by restricting $\varphi$ to the hypersurface $S_{\lambda}$, is given by 
    $$\psi_{\lambda} = r_1 \circ \pi,$$ where 
    $r_1$ is the Vieta involution with respect to the variable $y_1$ for the pencil \eqref{eq:pencilofsurfacesTsuda},
    and $\pi : (y_1,\dots y_{s-1},y_s) \mapsto (y_{s},y_1,\dots,y_{s-1})$ is a cyclic permutation of coordinates.

    Further, the instance of Tsuda's analogue of the QRT map in dimension $s$ given by the product $\Phi = r_s\circ r_{s-1}\circ \cdots \circ r_2\circ r_1$  of Vieta involutions associated with the pencil \eqref{eq:pencilofsurfacesTsuda} is related to $\psi_{\lambda}$ by $\Phi = \psi_{\lambda}^{-s}$.
\end{proposition}

\begin{proof}
    The hypersurfaces in the pencil \eqref{eq:pencilofsurfacesTsuda} are of multi-degree $(2,2,\dots,2)$ in $(\p^1)^{\times s}$.
    As such, each surface carries Vieta involutions (exchanging the two roots of the quadratic equation with respect to a single variable, while fixing the other variables).
    Applying these simultaneously to all surfaces in the pencil, they extend to birational self-maps of $(\p^1)^{\times s}$. 
    In particular, $r_1$ is given by 
    \begin{equation}
        \begin{aligned}
            &r_1 : (\p^1)^{\times s} \dashrightarrow (\p^1)^{\times s}, &&(y_1,\dots,y_s) \mapsto \left(\lambda - y_1-\cdots-y_s + \tfrac{a}{y_2}+\cdots+\tfrac{a}{y_{s}}, y_2,\dots,y_s \right). 
        \end{aligned}
    \end{equation}
    It is shown by direct calculation that the map $\psi_{\lambda}$ in \cref{eq:arbsintegratedonce} is given by $\psi_{\lambda}= r_{1}\circ \pi$,
    where  $\pi : (\p^1)^{\times s } \to (\p^1)^{\times s}$ is the cyclic permutation of coordinates as in the statement of the proposition,  which preserves each member of the pencil \eqref{eq:pencilofsurfacesTsuda}. 
    Since $\pi\circ r_i = r_{i+1} \circ \pi$, $i\in \BZ/s\BZ$, we have $r_1 \circ \cdots \circ r_s = \psi_{\lambda}^{s}$, and the result follows.
\end{proof}

It is important to note that, in general, Tsuda's higher-dimensional QRT maps are not Liouville integrable for pencils of generic multi-degree $(2,2,\dots,2)$ hypersurfaces.
The particular instance of a higher QRT map we pointed out as induced by the $(1,s)$-staircase reduction of the dKdV equation, as defined by the pencil \eqref{eq:pencilofsurfacesTsuda}, is exceptional in the sense that it is Liouville integrable.

\section{Regularisation as a pseudo-automorphism for  $s=2$}
\label{sec:pseudo-automorphisms2}

In this section we perform the regularisation of the birational map \eqref{eq:biratmapintro} as a pseudo-automorphism of a rational variety in the case $s=2$. 
The case of general $s\geq 2$, which will be established in \Cref{sec:pseudo-automorphismsgeq3} below, is a generalisation of this but we will first illustrate some of the computational methods used in the general case in the more concrete setting of dimension three.
We give definitions and conventions related to modification of birational maps to pseudo-automorphisms in \Cref{sec:pseudoautoappendix}.

   Recall that when $s=2$ the birational map \eqref{eq:biratmapintro} is given by
\begin{equation} \label{eq:biratmapautoq2}
        \varphi : (\BP^1)^{\times 3} \dashrightarrow (\BP^1)^{\times 3} , \qquad 
        \left(
\begin{array}{c}
x_1\\
x_2\\
x_3
\end{array}\right)
\mapsto 
\left(
\begin{array}{c}
x_{3} + \frac{a}{x_1} - \frac{a}{x_{2}}\\
x_1\\
x_2
\end{array}\right),
    \end{equation}
In this section we will establish the following.

\begin{proposition} \label{prop:pseudoautomorphismq2}
    The birational map $\varphi$ in \eqref{eq:biratmapautoq2} admits a modification through blowups to a pseudo-automorphism. 
    That is, there is a smooth rational 3-fold $X$ and a birational morphism 
    $$ \pi : X \longrightarrow (\BP^1)^{\times 3},$$
    such that $\widetilde{\varphi}$ defined by the commutative diagram 
    \begin{equation}
        \begin{tikzcd}
            X \arrow[r, dashed, "\widetilde{\varphi}"] \arrow[d, "\pi"] & X \arrow[d,"\pi"]\\
            (\BP^1)^{\times 3} \arrow[r,dashed,"\varphi"] &  (\BP^1)^{\times 3},
        \end{tikzcd}
    \end{equation}
    is a pseudo-automorphism of $X$, and $\pi$ is constructed as a composition of $17$ blowups along smooth subvarieties of codimension either 2 or 3.
\end{proposition}

\subsection{Divisorial contractions and singularity confinement for $s=2$.}

The obstruction to the birational map $\varphi$ in \cref{eq:biratmapautoq2} being a pseudo-automorphism without modification lies in the fact that there are prime divisors on $(\p^1)^{\times 3}$ which are contracted by $\varphi$ or $\varphi^{-1}$ to subvarieties of lower dimension (higher codimension).
Identifying these divisorial contractions, as well as the subvarieties in the ensuing orbits, is necessary to decide on a sequence of blowups to perform with the goal of constructing a modification to a pseudo-automorphism.

Establishing the orbits of contracted divisors is closely related to the analysis of birational maps performed in the context of the singularity confinement phenomenon \cite{GRP1991} (a.k.a.``singularity analysis''). 
It will be helpful to occasionally use terminology from singularity analysis in what follows, so we first give a rough outline of the method (see, e.g., \cite{Tak2001,Mase2018,CT2019,STC2025} for more examples of how this terminology is used in the context of regularisation of birational maps).

A ``singularity'' is constituted by a divisorial contraction (the loss of one or more degrees of freedom while iterating the mapping), and confinement of such a singularity refers to the situation where, for a divisor $D$ that is contracted by $\varphi$, there exists $k \in\BZ_{>1}$ such that $(\varphi^k)_*(D)$ is again a divisor (i.e. the lost degree(s) of freedom is (are) recovered after finitely many further iterations). 
The sequence of subvarieties in the orbit of $D$ under $\varphi$, up until its return to a divisor, is referred to as a (confined) singularity pattern. 
In the case where $(\varphi^k)_*(D)=D$ for some $k\in \BZ_{\neq 0}$, the singularity pattern is called cyclic. Otherwise, a confined singularity pattern is called open.
The collection of data consisting of all singularity patterns for a map will be referred to as its singularity structure.

The singularity structure of the birational map \eqref{eq:biratmapautoq2} is established in the following lemma.

\begin{lemma}
\label{lem:singularitystructures=2}
    The prime divisors contracted by $\varphi$, as well as their orbits under further iterations before returning to codimension one, are as follows:
    \begin{description}
    \item[open pattern] The prime divisor given by $\{x_1=0\}$ is contracted to a curve by $\varphi$. The return to codimension one occurs after four further iterations, with 
    $$(\varphi^5)_{*}(\{x_1=0\}) = \{x_{3}=0\}.$$
    This involves the following sequence of subvarieties of $(\BP^1)^{\times 3}$:
    \begin{equation*}
    \begin{gathered}
        \{x_1=0\} \to 
        \{x_1=\infty, \,x_2=0\} \to
        \{x_1=\infty,\, x_2=\infty,\,x_3=0\} \to \\
        \{x_1=0, \, x_2=\infty, \,x_3=\infty\} \to 
        \{x_2=0, \, x_3=\infty\} \to \{x_3=0\}.
    \end{gathered}
    \end{equation*}
    \item[cyclic pattern] The prime divisor given by $\{x_2=0\}$ is contracted to a curve by $\varphi$. The return to codimension one occurs after three further iterations with 
    $$(\varphi^4)_* \{ x_2=0\} = \{x_2=0\}.$$
    This involves the following sequence of subvarieties:
    \begin{equation*}
        \begin{gathered}
            \{x_2=0\} \to 
            \{x_1=\infty, \,x_{3}=0\} \to 
            \{x_2=\infty, \,x_1x_{3}+a=0\} \to 
            \{x_1=0, \, x_{3}=\infty\}\to \{x_2=0\}.
        \end{gathered}
    \end{equation*}
    \end{description}
\end{lemma}
\begin{proof}
    Isolating the divisors $\{x_1=0\}$ and $\{x_2=0\}$ as the only divisorial contractions of $\varphi$ is straightforward, e.g. by computation of the Jacobian of $\varphi$ in charts from the standard atlas for $(\p^1)^{\times 3}$.

    The open pattern and the cyclic pattern are both established by direct computation, by working with iterations $\varphi^k$, $k=1,2,\dots$ of the birational map. 
    Since some of the subvarieties appearing in the patterns are contained in the indeterminate locus in $(\p^1)^{\times 3}$ of $\varphi$, not all subvarieties in the patterns can be computed directly in terms of images under a single iteration of $\varphi$, and considering images of the initial subvarieties under the composed map is necessary.
    
    Alternatively, these patterns can be obtained by 
    introducing a formal perturbation of the initial prime divisor in the pattern, and computing successive images of the perturbed divisor under $\varphi$.
    For example, to establish the open pattern, one considers the subvariety $\{x_1=\varepsilon\}$, where $\varepsilon$ is a formal parameter, and computes the values of iterates as formal series in $\varepsilon$, keeping track of sufficiently many terms in the expansions. The results of the computations are as follows, in which some higher-order terms in $\varepsilon$ that are required for the computation are omitted for the sake of brevity:

 \begin{equation*}
    \begin{aligned}
\left(
\begin{array}{c}
\varepsilon\\
x_2\\
x_3
\end{array}\right) 
&\xrightarrow{\varphi} 
\left(
\begin{array}{c}
a \varepsilon^{-1}+x_3-\tfrac{a}{x_2}\\
\varepsilon\\
x_2
\end{array}\right) 
\xrightarrow{\varphi} 
\left(
\begin{array}{c}
- a \varepsilon^{-1}+x_2+\mathcal{O}(\varepsilon)\\
a \varepsilon^{-1}+x_3-\tfrac{a}{x_2}\\
\varepsilon\\
\end{array}\right) 
\\
&\xrightarrow{\varphi} 
\left(
\begin{array}{c}
- \varepsilon +\left( \tfrac{x_3 - x_2}{a}-\tfrac{1}{x_2}\right)\varepsilon^2+\mathcal{O}(\varepsilon^3)\\
- a \varepsilon^{-1}+x_2+\mathcal{O}(\varepsilon)\\
a \varepsilon^{-1}+x_3-\tfrac{a}{x_2}
\end{array}\right) 
\xrightarrow{\varphi} 
\left(
\begin{array}{c}
x_2 + \mathcal{O}(\varepsilon)\\
- \varepsilon +\left( \tfrac{x_3 - x_2}{a}-\tfrac{1}{x_2}\right)\varepsilon^2+\mathcal{O}(\varepsilon^3)\\
- a \varepsilon^{-1}+x_2+\mathcal{O}(\varepsilon)\\
\end{array}\right) 
\\
&\xrightarrow{\varphi} 
\left(
\begin{array}{c}
x_3 + \mathcal{O}(\varepsilon)\\
x_2 + \mathcal{O}(\varepsilon)\\
- \varepsilon +\left( \tfrac{x_3 - x_2}{a}-\tfrac{1}{x_2}\right)\varepsilon^2+\mathcal{O}(\varepsilon^3)
\end{array}\right).
\end{aligned}
\end{equation*}

In the formal limit as $\varepsilon\to 0$, we recover the sequence of subvarieties in the open pattern. 
The cyclic pattern can be verified similarly, considering a formal perturbation by $\varepsilon$ of the initially contracted subvariety $\{x_2=0\}$, and computing as above:
\begin{equation*}
    \begin{aligned}
\left(
\begin{array}{c}
x_1\\
\varepsilon\\
x_3
\end{array}\right) 
&\xrightarrow{\varphi} 
\left(
\begin{array}{c}
- a \varepsilon^{-1} + \left(x_3+\tfrac{a}{x_1}\right)\\
x_1\\
\varepsilon
\end{array}\right) 
\xrightarrow{\varphi} 
\left(
\begin{array}{c}
- \tfrac{a}{x_1} +\mathcal{O}(\varepsilon^2)\\
- a \varepsilon^{-1} + \left(x_3+\tfrac{a}{x_1}\right)\\
x_1
\end{array}\right) 
\\
&\xrightarrow{\varphi} 
\left(
\begin{array}{c}
\varepsilon +\mathcal{O}(\varepsilon^2)\\
- \tfrac{a}{x_1} +\mathcal{O}(\varepsilon^2)\\
- a \varepsilon^{-1} + \left(x_3+\tfrac{a}{x_1}\right)
\end{array}\right)
\xrightarrow{\varphi} 
\left(
\begin{array}{c}
-\tfrac{x_1^2x_3}{a} + \mathcal{O}(\varepsilon)\\
\varepsilon +\mathcal{O}(\varepsilon^2)\\
- \tfrac{a}{x_1} +\mathcal{O}(\varepsilon^2)
\end{array}\right).
\end{aligned}
\end{equation*}
\end{proof}

\subsection{Sequence of blowups and modification to a pseudo-automorphism for $s=2$.}

The subvarieties in the orbits under $\varphi$ of the contracted prime divisors $\{x_1=0\}$ and $\{x_2=0\}$ identified in \Cref{lem:singularitystructures=2} require blowing up to regularise $\varphi$ as a pseudo-automorphism on a rational variety $X$. 
In this section we give the sequence of blowups leading to the rational variety $X$ and establish \Cref{prop:pseudoautomorphismq2} by direct computation in charts.
Examples of similar computations in dimension 4 can be found in, e.g., \cite{CT2019,CT2020,Tak2024,STC2025}, so we will omit some computational details. 
The exceptional divisors of the blowups and the corresponding subvarieties in the open and cyclic patterns identified in \Cref{lem:singularitystructures=2} are summarised in \Cref{fig:patternss=2}.

\begin{notation}
    Our conventions for introducing charts in performing blowups along smooth subvarieties are provided in \Cref{sec:pseudoautoappendix}, specifically \cref{def:blowupandchartscodim}.
We use $X_i = 1/x_i$, $i=1,2,3$ to indicate the coordinates in the neighbourhood of infinity in each of the $\p^1$-factors of $(\p^1)^{\times 3}$. 
We will prioritise notation for exceptional divisors ahead of centres of corresponding blowups, so will denote by 
$\mathrm{V}_{E}$ the centre of the blowup with exceptional divisor $E$.
We will also use, as is common, the same symbol for a divisor as for its pullback under any further blowups, and also use the same symbol for linearly equivalent divisors.
\end{notation}

It is convenient to first blow up $(\p^1)^{\times 3}$ at three points (irreducible subvarieties of codimension 3), given by
\begin{equation} \label{eq:codim3centress=2}
\begin{aligned}
    \mathrm{V}_{G_1} &= \{x_1=0, \, x_2=\infty,\,x_3=\infty\}\subset (\p^1)^{\times 3}, \\
    \mathrm{V}_{G_2} &= \{x_1=\infty, \, x_2=0,\,x_3=\infty\}\subset (\p^1)^{\times 3}, \\
    \mathrm{V}_{G_3} &= \{x_1=\infty, \, x_2=\infty, \, x_3=0\}\subset (\p^1)^{\times 3}. \\
\end{aligned}
\end{equation}
Since $\mathrm{V}_{G_1},\mathrm{V}_{G_2},\mathrm{V}_{G_3}$ are disjoint, we blow up $\mathrm{V}_{G} := \mathrm{V}_{G_1}\cup \mathrm{V}_{G_2}\cup \mathrm{V}_{G_3}$ and denote the resulting rational 3-fold by $\operatorname{Bl}_{\mathrm{V}_{G}}$ and the associated blowup projection by 
\begin{equation} \label{eq:piGs=2}
\pi_{G} : \operatorname{Bl}_{\mathrm{V}_{G}} (\p^1)^{\times 3} \rightarrow  (\p^1)^{\times 3}, \qquad \pi_{G}^{-1}(\mathrm{V}_{G_i})=G_i, \quad i=1,2,3.   
\end{equation}
Each of the three exceptional divisors $G_i$, $i=1,2,3$, is covered by three local charts $(r_{1,i}, s_{1,i},t_{1,i})$, $(r_{2,i}, s_{2,i},t_{2,i})$, $(r_{3,i}, s_{3,i},t_{3,i})$ defined according to the convention in \cref{def:blowupandchartscodim}, with the extra index $i$ indicating which of the $G_i$ they cover. 
For instance, in the three charts covering the exceptional divisor $G_1$, the blowup projection is written as
\begin{equation} \label{eq:projectionGinchartss=2}
    \begin{aligned}
        \pi _G : (r_{1,1}, s_{1,1},t_{1,1})
        &\mapsto 
        (x_1,x_2,x_3)=
        \left(r_{1,1} t_{1,1}, \frac{1}{s_{1,1}t_{1,1}}, \frac{1}{t_{1,1}} \right), &G_1 : \{t_{1,1}=0\}, \\
        \pi _G : (r_{2,1}, s_{2,1},t_{2,1})
        &\mapsto 
        (x_1,x_2,x_3)=
        \left(r_{2,1} t_{2,1}, \frac{1}{t_{2,1}}, \frac{1}{s_{2,1} t_{2,1}} \right), &G_1 : \{t_{2,1}=0\}, \\
        \pi _G : (r_{3,1}, s_{3,1},t_{3,1})
        &\mapsto 
        (x_1,x_2,x_3)=
        \left( t_{3,1}, \frac{1}{r_{3,1}t_{3,1}}, \frac{1}{s_{3,1} t_{3,1}} \right), &G_1 : \{t_{3,1}=0\},
    \end{aligned}
\end{equation}

We now perform a sequence of blowups along smooth curves given by strict transforms of the remaining subvarieties in the open and cyclic patterns identified in \Cref{lem:singularitystructures=2}. 
Some of these will be infinitely near, and we indicate this in the notation for exceptional divisors, i.e. $E_i^{(2)}$ is the exceptional divisor of the blowup along a smooth subvariety contained in the exceptional divisor $E_i^{(1)}$ of a previous blowup, and similarly for $F_j^{(1)}$ and $F_j^{(2)}$.
The centers of these blowups are given in coordinates introduced according to the convention in \Cref{def:blowupandchartscodim} as follows, in which arrows indicate when exceptional divisors are infinitely near.

Firstly, to resolve the divisorial contraction in the open pattern, we blow up along the following sequence of subvarieties, which we specify in coordinates for $\operatorname{Bl}_{G}(\p^1)^{\times 3}$ :

\begin{equation}
    \begin{aligned}
        \mathrm{V}_{E_1^{(1)}} &: \left\{
            r_{1,2} = \tfrac{x_3}{x_1}=0,\,
            s_{1,2} = x_2x_3=0
        \right\}
        \quad\longleftarrow\quad
        \mathrm{V}_{E_1^{(2)}} : \left\{
            U_1^{(1)}-a
            = \frac{s_{1,2}}{r_{1,2}}-a=0,\,
            V_1^{(1)} = r_{1,2}=0
        \right\}, \\[1ex]
        \mathrm{V}_{E_2^{(1)}} &: \left\{
            s_{3,3}+a = x_1x_3+a=0,\,
            t_{3,3} = \tfrac{1}{x_1}=0
        \right\}
        \quad\longleftarrow\quad
        \mathrm{V}_{E_2^{(2)}} : \left\{
            r_{3,3}+1 = \tfrac{x_1}{x_2}+1=0,\,
            v_2^{(1)} = t_{3,3}=0
        \right\}, \\[1ex]
        \mathrm{V}_{E_3^{(1)}} &: \left\{
            r_{1,1}+a = x_1x_3+a=0,\,
            t_{1,1} = \tfrac{1}{x_3}=0
        \right\}
        \quad\longleftarrow\quad
        \mathrm{V}_{E_3^{(2)}} : \left\{
            s_{1,1}+1 = \tfrac{x_3}{x_2}+1=0,\,
            v_3^{(1)} = t_{1,1}=0
        \right\}, \\[1ex]
        \mathrm{V}_{E_4^{(1)}} &: \left\{
            r_{3,2} = x_1x_2=0,\,
            s_{3,2} = \tfrac{x_1}{x_3}=0
        \right\}
        \quad\longleftarrow\quad
        \mathrm{V}_{E_4^{(2)}} : \left\{
            u_4^{(1)}-a
            = \frac{r_{3,2}}{s_{3,2}}-a=0,\,
            v_4^{(1)} = s_{3,2}=0
        \right\}.
    \end{aligned}
\end{equation}
The coordinates $u_i^{(1)},v_i^{(1)}$ and $U_i^{(1)},V_i^{(1)}$ are introduced to cover the exceptional divisor $E_i^{(1)}$ according to the convention in \cref{def:blowupandchartscodim}, with the extra indices specifying which exceptional divisor they cover.

Secondly, to resolve the divisorial contraction associated with the cyclic pattern, we perform blowups along the following centres, in which we denote the coordinates introduced to cover $F_i^{(1)}$ by $\tilde{u}_i^{(1)},\tilde{v}_i^{(1)},\tilde{U}_i^{(1)},\tilde{V}_i^{(1)}$, to distinguish them from those introduced for $E_i^{(1)}$ above: 
\begin{equation}
    \begin{aligned}
        \mathrm{V}_{F_1^{(1)}} &: \left\{
            r_{2,3} = \tfrac{x_2}{x_1}=0,\,
            s_{2,3} = x_2x_3=0
        \right\}
        \quad\longleftarrow\quad
        \mathrm{V}_{F_1^{(2)}} : \left\{
            \tilde{U}_1^{(1)}+a
            = \frac{s_{2,3}}{r_{2,3}}+a=0,\,
            \tilde{V}_1^{(1)} = r_{2,3}=0
        \right\}, \\[1ex]
        \mathrm{V}_{F_2^{(1)}} &: \left\{
            X_2 = \tfrac{1}{x_2}=0,\,
            x_3+\tfrac{a}{x_1}=0
        \right\}
        \quad\longleftarrow\quad
        \mathrm{V}_{F_2^{(2)}} : \left\{
            \tilde{U}_2^{(1)}
            = \frac{x_3+a/x_1}{X_2}=0,\,
            \tilde{V}_2^{(1)} = X_2=0
        \right\}, \\[1ex]
        \mathrm{V}_{F_3^{(1)}} &: \left\{
            r_{2,1} = x_1x_2=0,\,
            s_{2,1} = \tfrac{x_2}{x_3}=0
        \right\}
        \quad\longleftarrow\quad
        \mathrm{V}_{F_3^{(2)}} : \left\{
            \tilde{u}_3^{(1)}+a
            = \frac{r_{2,1}}{s_{2,1}}+a=0,\,
            \tilde{v}_3^{(1)} = s_{2,1}=0
        \right\}.
    \end{aligned}
\end{equation}
The correspondence between singularity patterns and exceptional divisors of the blowups is summarised in \Cref{fig:patternss=2}.
\begin{remark}
    We disregard the choice of order in which the subvarieties should be blown up, since the natural comparison maps relating varieties obtained through blowups performed in different orders will be pseudo-isomorphisms, see \Cref{lem:orderofblowups}. Discussion of this in the context of regularising birational maps as pseudo-automorphisms can also be found in \cite{BK2008,CT2019}.
\end{remark}

\begin{figure}[htb]
\begin{equation*}
\underset{
\begin{tikzcd}
    G_1 -E_3^{(1)}
\end{tikzcd}
}
{    \left(\begin{array}{c}
0\\
\infty\\
\infty
\end{array}\right) 
}
\to 
\underset{
\begin{tikzcd}
    {}^{{\color{white} (1)}} G_2^{{\color{white} (1)} }
\end{tikzcd}
}
{    \left(\begin{array}{c}
\infty\\
0\\
\infty
\end{array}\right) 
}
\to 
\underset{
\begin{tikzcd}
    G_3 - E_2^{(1)}
\end{tikzcd}
}
{    \left(\begin{array}{c}
\infty\\
\infty\\
0
\end{array}\right) 
}
\end{equation*}

\vspace{1em}
\makebox[\textwidth][c]{%
\resizebox{\textwidth}{!}{
\(\displaystyle
\underset{
\begin{tikzcd}
    H_2 - E_1^{(1)}-E_4^{(1)}-G_2
\end{tikzcd}
}
{    \left(\begin{array}{c}
*\\
0\\
*
\end{array}\right) 
}
\to 
\underset{
\begin{tikzcd}
F_1^{(2)} \arrow[d]\\
    F_1^{(1)}-F_1^{(2)}  
\end{tikzcd}
}
{    \left(\begin{array}{c}
\infty\\
*\\
0
\end{array}\right) 
}
\to 
\underset{
\begin{tikzcd}
    F_2^{(2)} \arrow[d] \\
    F_2^{(1)}-F_2^{(2)}
\end{tikzcd}
}
{    \left(\begin{array}{c}
-a/u\\
\infty\\
u
\end{array}\right) 
}
\to 
\underset{
\begin{tikzcd}
    F_3^{(2)} \arrow[d] \\
     F_3^{(1)}-F_3^{(2)}  
\end{tikzcd}
}
{    \left(\begin{array}{c}
0\\
*\\
\infty
\end{array}\right) 
}
\to 
\underset{
\begin{tikzcd}
    H_2 - E_1^{(1)}-E_4^{(1)}-G_2
\end{tikzcd}
}
{    \left(\begin{array}{c}
*\\
0\\
*
\end{array}\right) 
}
\)

}}
\vspace{1em}

\makebox[\textwidth][c]{%
\resizebox{\textwidth}{!}{
\(\displaystyle
\underset{
\begin{tikzcd}
    H_1 - F_3^{(1)}-G_1
\end{tikzcd}
}
{    \left(\begin{array}{c}
0\\
*\\
*
\end{array}\right) 
}
\to 
\underset{
\begin{tikzcd}
    E_1^{(2)} \arrow [d]\\
    E_1^{(1)} - E_1^{(2)}
\end{tikzcd}
}
{    \left(\begin{array}{c}
\infty\\
0\\
*
\end{array}\right) 
}
\to 
\underset{
\begin{tikzcd}
    E_2^{(2)} \arrow[d] \\
    E_2^{(1)}-E_2^{(2)}\arrow[d]\\
    G_3 -E_2^{(1)}
\end{tikzcd}
}
{    \left(\begin{array}{c}
\infty\\
\infty\\
0
\end{array}\right) 
}
\to 
\underset{
\begin{tikzcd}
    E_3^{(2)} \arrow[d] \\
    E_3^{(1)} - E_3^{(2)} \arrow[d]\\
    G_1-E_3^{(1)} 
\end{tikzcd}
}
{    \left(\begin{array}{c}
0\\
\infty\\
\infty
\end{array}\right) 
}
\to 
\underset{
\begin{tikzcd}
    E_4^{(2)} \arrow[d]\\
    E_4^{(1)}  - E_4^{(2)}
\end{tikzcd}
}
{    \left(\begin{array}{c}
*\\
0\\
\infty
\end{array}\right) 
}
\to 
\underset{
\begin{tikzcd}
    H_{3}-F_1^{(1)}-G_3
\end{tikzcd}
}
{    \left(\begin{array}{c}
*\\
*\\
0
\end{array}\right) 
}
\)
}}
\caption{Singularity patterns and corresponding exceptional divisors for $s=2$. Vertical arrows of the form $E\to D$ indicate when $D$ is the strict transform under the blowup leading to $E$ of a divisor which contains the centre $\mathrm{V}_{E}$ with multiplicity one.
Divisors aligned on the same row are mapped birationally by $\widetilde{\varphi}$.}
\label{fig:patternss=2}
\end{figure}

The assertion of \Cref{prop:pseudoautomorphismq2}, that $\varphi$ becomes a pseudo-automorphism $\widetilde{\varphi}$ of the smooth rational 3-fold $X$ obtained through the blowups, is verified by computation in local charts. 
This kind of computation is standard, so we present only some illustrative examples, using the notation explained as follows.

\begin{notation} \label{not:barsandequalities}
    We will often write the birational mapping $\varphi$ and its modifications in different charts for the domain and target $3$-folds, so we will use bars to indicate charts for the target. 
We will also sometimes write the map using equalities between coordinates of points in the domain and their images in coordinates for the target.
To illustrate this, the map $\varphi:(\p^1)^{\times 3} \dashrightarrow (\p^1)^{\times 3}$ in \cref{eq:biratmapautoq2} in the coordinates $x_1,x_2,x_3$ for both the domain and target would be written as
$$ \bar{x}_1 = x_3 + \tfrac{a}{x_1}-\tfrac{a}{x_2}, \quad \bar{x}_2 = x_1, \quad \bar{x}_3 = x_2.$$
We will also, as has already been done above, use equalities to indicate relations between charts on a single copy of the variety and charts on blowups of it. 
For example, the relation between the coordinates $r_{1,1},s_{1,1},t_{1,1}$ for $\operatorname{Bl}_G(\p^1)^{\times3}$ and $x_1,X_2,X_3$ for $(\p^1)^{\times 3}$ under the birational projection $\pi_{G}$ in \cref{eq:projectionGinchartss=2} would be written as
$$r_{1,1} = \frac{x_1}{X_3}, \quad s_{1,1} = \frac{X_2}{X_3}, \quad t_{1,1} = X_3.$$
\end{notation}

First consider the lift of $\varphi$ by the projection $\pi_{G}$ in \cref{eq:piGs=2} of the preliminary blowups.
We will demonstrate how to verify that under the birational self-map $\pi_{G}^{-1}\circ \varphi \circ \pi_{G}$ of $\operatorname{Bl}_{\mathrm{V}_{G}}(\p^1)^{\times 3}$, the exceptional divisors $G_i$, $i=1,2,3$ are mapped as follows:
$$G_1 
\xrightarrow{~(\pi_{G}^{-1}\circ \varphi \circ \pi_{G})_*~} 
G_2
\xrightarrow{~(\pi_{G}^{-1}\circ \varphi \circ \pi_{G})_*~} 
G_3 
\xrightarrow{~(\pi_{G}^{-1}\circ \varphi \circ \pi_{G})_*~} 
G_1.$$
To verify the first arrow, we consider the map first in coordinates $(r_{1,1},s_{1,1},t_{1,1})$ and $(\bar{r}_{1,2},\bar{s}_{1,2},\bar{t}_{1,2})$ for the domain and target respectively.
This gives
$$
\bar{r}_{1,2}= \frac{r_{1,1} }{s_{1,1}\left( a + r_{1,1} - a r_{1,1}s_{1,1}t_{1,1}^2\right)},\quad \bar{s}_{1,2} = \frac{r_{1,1}}{s_{1,1}}, \quad \bar{t}_{1,2} = s_{1,1} t_{1,1}. 
$$
Noting that, in these charts, $G_1$ in the domain is given by $t_{1,1}=0$ while $G_2$ in the target is given by $\bar{t}_{1,2}=0$, we see by substitution that they are birationally mapped:
$$
\bar{r}_{1,2} |_{t_{1,1}=0}= \frac{r_{1,1} }{s_{1,1}\left( a + r_{1,1} \right)},\quad 
\bar{s}_{1,2}|_{t_{1,1}=0} = \frac{r_{1,1}}{s_{1,1}}, \quad 
\bar{t}_{1,2}|_{t_{1,1}=0} = 0. 
$$ 
The induced birational maps between $G_2\to G_3$ and $G_3 \to G_1$ are established similarly.

We now consider the lift $\widetilde{\varphi}$ of $\varphi$ to $X$. 
To verify whether the divisorial contraction at the start of the open pattern is resolved, we consider the map $\varphi$ first in charts with coordinates $(x_1,x_2,x_3)$ and $(\bar{X}_1,\bar{x}_2,\bar{x}_3)$, which is given by 
\begin{equation*}
    \bar{X}_1 = \frac{x_1 x_2}{a x_2 +x_1(x_2x_3-a)}, \quad \bar{x}_2=x_1,\quad \bar{x}_3=x_2,
\end{equation*}
and we see the divisorial contraction of $\{x_1=0\}$ to $\{\bar{X}_1=0, \bar{x}_2=0\}$. 
Since this contains the centre $\mathrm{V}_{G_2}$, we consider the lift of $\varphi$ to have target $\Bl_{\mathrm{V}_G} (\p^1)^{\times 3}$, and use coordinates $(x_1,x_2,x_3)$ and $(r_{1,2},s_{1,2},t_{1,2})$. 
This shows that the (strict transform under $\pi_G$) of $\{x_1=0\}$ is contracted to $\mathrm{V}_{E_1^{(1)}}$, given in coordinates by 
$$\mathrm{V}_{E_1^{(1)}} : \{r_{1,2}=0,\,\,s_{1,2}=0\}.$$ 
Lifting the map under the blowup along  $\mathrm{V}_{E_1^{(1)}}$, in coordinates $(U_1^{(1)},V_1^{(1)},t_{1,2})$ given by 
$$ U_1^{(1)} = \frac{s_{1,2}}{r_{1,2}} = \frac{x_2}{X_1} = x_1 x_2,  \qquad V_1^{(1)}= r_{1,2}=\frac{X_1}{X_3} = \frac{x_3}{x_1}, \qquad t_{1,2}= X_3 = \frac{1}{x_3},$$
for the target. Explicitly, one finds 
\begin{equation*}
    \bar{U}_1^{(1)} = \bar{x}_1\bar{x}_2=\frac{a x_2 - a x_1 + x_1x_2x_3}{x_2}, \qquad \bar{V}_1^{(1)} = \frac{\bar{x}_3}{\bar{x}_1} = \frac{x_1 x_2^2}{a x_2-ax_1 + x_1 x_2 x_3}, \qquad \bar{t}_{1,2} = \frac{1}{\bar{x}_3} = \frac{1}{x_2},
\end{equation*}
and the divisor corresponding to $\{x_1=0\}$ is still contracted to a subvariety of codimension 2, given by 
$$\mathrm{V}_{E_1^{(2)}} : \{\bar{U}_1^{(1)}=a, \,\, \bar{V}_1^{(1)}=0 \},$$
contained in the exceptional divisor $E_1^{(1)}$.
After the blowup of $\mathrm{V}_{E_1^{(2)}}$, we see that in the coordinates 
$$ u_1^{(2)} = \frac{U_1^{(1)}-a}{V_1^{(1)}} = \frac{x_2 X_3-a X_1 X_3}{X_1^2} , \quad v_1^{(2)}=V_1^{(1)} = \frac{X_1}{X_3}, \quad t_{1,2}=X_3$$
for the target that the divisorial contraction has been resolved:
$$ \bar{u}_1^{(2)}|_{x_1=0} = \frac{a(x_2x_3-a)}{x_2^2} , \quad \bar{v}_1^{(2)}|_{x_1=0}=0, \quad \bar{t}_{1,2}|_{x_1=0}=\frac{1}{x_2}.$$
The strict transform of $\{x_1=0\}$ under the blowups corresponds, with the choice of generators for $H^2(X,\BZ)\cong \Pic(X)$ made in \cref{eq:picXs=2} below, to $H_1-F_3^{(1)}-G_1$, as reflected in \Cref{fig:patternss=2}.

Next, we consider the movement under the map of the exceptional divisor $E_1^{(2)}$ and the strict transform $E_1^{(1)}-E_1^{(2)}$. 
In coordinates $ U_1^{(1)},V_1^{(1)},t_{1,2}$ for the domain and 
$$ u_2^{(1)}=\frac{s_{3,3} +a}{t_{3,3}}=\frac{x_3 +a X_1}{X_1^2},  \quad v_2^{(1)}=t_{3,3} = X_1, \quad r_{3,3} = \frac{X_2}{X_1},$$
for the target, we find that
$$ \bar{u}_2^{(1)}|_{V_1^{(1)}=0} = - \frac{a}{t_{1,2}}, \quad \bar{v}_2^{(1)}|_{V_1^{(1)}=0} = 0 , \quad \bar{r}_{3,3}|_{V_1^{(1)}=0} = - \frac{a}{U_1^{(1)}},$$
and the strict transform $E_1^{(1)}-E_1^{(2)}$ is birationally mapped to $E_2^{(1)}-E_2^{(2)}$. 
Further, in the coordinates $u_1^{(2)}, v_1^{(2)},t_{1,2}$ for the domain (introduced above) and the coordinates 
$$ u_2^{(2)} = \frac{r_{3,3}+1}{v_2^{(1)}} = \frac{X_2+X_1}{X_1^2}, \quad v_2^{(2)} = v_2^{(1)} = t_{3,3} =X_1, \quad u_2^{(1)}=\frac{s_{3,3} +a}{t_{3,3}}=\frac{x_3 +a X_1}{X_1^2}, $$
for the target, we find 
$$ \bar{u}_2^{(2)}|_{v_1^{(2)}=0} = - \frac{a + u_1^{(2)}}{a t_{1,2}}, \quad 
\bar{v}_{2}^{(2)}|_{v_1^{(2)}=0} = 0, \quad 
u_2^{(1)}|_{v_1^{(2)}=0} = - \frac{a}{t_{1,2}},
$$
so $E_1^{(2)}$ is birationally mapped to $E_2^{(2)}$.
The birational maps induced from $E_2^{(1)}-E_2^{(2)}$ and $E_2^{(2)}$ to $E_3^{(1)}-E_3^{(2)}$ and $E_3^{(2)}$, then subsequently to $E_4^{(1)}-E_4^{(2)}$ and $E_4^{(2)}$ are established similarly, as shown in \cref{fig:patternss=2}. 
At the end of the open pattern, $E_4^{(2)}$ being mapped to $H_3-F_1^{(1)}-G_3$ (the strict transform of $\{x_3=0\}$) can be seen using the coordinates $(u_4^{(2)},v_4^{(2)},t_{3,2})$, defined by 
$$ u_{4}^{(2)}= \frac{u_4^{(1)}-a}{v_4^{(1)}} = \frac{r_{3,2}-a s_{3,2}}{s_{3,2}^2} = \frac{X_1(x_2 -a X_3) }{X_3^2} ,\quad v_4^{(2)}= v_4^{(1)}=s_{3,2}=\frac{X_3}{X_1}, \quad t_{3,2} = X_1,$$
and we see that 
$$\bar{x}_1|_{v_4^{(2)}=0} = \frac{a^2t_{3,2}^2 +u_4^{(2)}}{a t_{3,2}}, \quad 
\bar{x}_2|_{v_4^{(2)}=0} = \frac{1}{t_{3,2}}, \quad 
\bar{x}_3|_{v_4^{(2)}=0} = 0.$$
The fact that the divisorial contraction in the cyclic pattern is resolved and that all divisors are mapped birationally to divisors, as summarised in \Cref{fig:patternss=2}, is verified by similar calculations in charts.

\subsection{Induced action on cohomology and degree growth for $s=2$.}

The pseudo-automorphism $\widetilde{\varphi}$ of the smooth rational 3-fold $X$ induces by pushforward a linear map on $H^2(X,\BZ)$.
We work with the identification of $H^2(X,\BZ)$  with the group of divisors modulo linear equivalence, see \Cref{sec:pseudoautoappendix}, which can be written in terms of generators as  
\begin{equation} \label{eq:picXs=2}
    H^2(X,\BZ) \cong \BZ H_1\oplus \BZ H_2\oplus \BZ H_3 \oplus \bigoplus_{i=1}^{4} \BZ E_i^{(1)}\oplus \bigoplus_{i=1}^{4} \BZ E_i^{(2)}\oplus \bigoplus_{j=1}^{3} \BZ F_j^{(1)}\oplus \bigoplus_{j=1}^{3} \BZ F_j^{(2)}\oplus \bigoplus_{k=1}^{3} \BZ G_k,
\end{equation}
where $H_i$, $i=1,2,3$ is the divisor class of the pullback to $X$ of a hypersurface in $(\p^1)^{\times 3}$ of the form $\{x_i=\text{constant}\}$, and the remaining generators are classes of exceptional divisors arising in the sequence of blowups, pulled back under any subsequent blowups.
We establish the induced action on $H^2(X,\BZ)$ as follows.

\begin{proposition} \label{prop:pushforwardq2}
    The pseudo-automorphism $\widetilde{\varphi}$ induces, via pushforward, the action on $H^2(X,\BZ)$ defined by
    \begin{equation}
        \widetilde{\varphi}_*  \left\{
        \begin{aligned}
        H_{1} &\mapsto H_2, \quad 
        H_2 \mapsto H_3, \\
        H_{3} &\mapsto H_1+H_2+H_3 - E_1^{(1)}-E_1^{(2)}-E_2^{(1)} - F_1^{(1)}-F_1^{(2)}-G_2-G_3, \\
        E_i^{(1)}& \mapsto E_{i+1}^{(1)}, \quad 
        E_i^{(2)} \mapsto E_{i+1}^{(2)}, \quad i=1,2,3,\\
        E_4^{(1)} &\mapsto H_3 - F_1^{(2)}-G_3, \qquad E_4^{(2)} \mapsto H_3 - F_1^{(1)}-G_3,\\
        F_j^{(1)}& \mapsto F_{j+1}^{(1)}, \quad 
        F_j^{(2)} \mapsto F_{j+1}^{(2)}, \quad j=1,2,\\
        F_3^{(1)} &\mapsto H_2-E_1^{(2)}-E_4^{(1)}-G_2, \qquad 
        F_3^{(2)} \mapsto H_2-E_1^{(1)}-E_4^{(1)}-G_2, \\
        G_1 &\mapsto G_2+E_4^{(1)}, \quad 
        G_2 \mapsto G_3 - E_2^{(1)}, \quad 
        G_3 \mapsto G_1.
        \end{aligned}
        \right.
    \end{equation}  
\end{proposition}

\begin{proof}
The computations required to establish the action of $\widetilde{\varphi}_*$ on the generators of $H^2(X,\BZ)$ are standard, and for this case were mostly already performed when verifying that $\widetilde{\varphi}$ is a pseudo-automorphism of $X$.
For example, the actions on $E_i^{(1)}$, $E_i^{(2)}$ can be deduced from the computation of the movement of the corresponding exceptional divisors under $\widetilde{\varphi}$. 
A few additional computations are required. For example to obtain $\widetilde{\varphi}_*(E_4^{(2)})=H_3-F_1^{(1)}-G_3$, one computes the element of $H^2(X,\BZ)$ corresponding to the strict transform of $\{x_3=0\}$, to which $E_4^{(2)}$ is mapped at the end of the open pattern, as well as a similar computation for the action on $F_3^{(2)}$ in the cyclic pattern.
The action on hyperplane classes $H_1,H_2$ can be read off directly from the mapping, and the action on $H_3$ can either be obtained by computing the divisor class of the strict transform of the image of a hypersurface of generic constant $x_3$, or by noting that the strict transform of $\{x_3=\infty\}$ ($H_3- G_1-G_2-F_3^{(1)}-E_4^{(1)}$) is mapped to the strict transform of $\{x_1=\infty\}$ ($H_1-G_2-G_3-F_1^{(1)}-E_1^{(1)}$).

\end{proof}

The matrix representing $\widetilde{\varphi}_*$ with respect to the basis provided by the generators of $H^2(X,\BZ)$ as in \cref{eq:picXs=2} can be computed directly from the result \Cref{prop:pushforwardq2}. 
It only has eigenvalues with modulus 1 and its Jordan normal form has one block of size $3$, associated with the eigenvalue $1$, all other blocks being of size $1$. 
This is sufficient to deduce that the degree growth of the map $\varphi$ is quadratic, which will be established in the case of general $s\geq 2$ in \Cref{sec:pseudo-automorphismsgeq3} below.

\section{Regularisation as a pseudo-automorphism when $s \geq 3$} \label{sec:pseudo-automorphismsgeq3}

We now consider the case of the birational map \eqref{eq:biratmapintro} with $s\in\BZ$, $s\geq 3$ arbitrary, which we recall is derived from the recursion
    \begin{equation} \label{eq:reductionqarb}
        u_{n+{s+1}} - u_n = \frac{a}{u_{n+s}} - \frac{a}{u_{n+1}}, \quad a\in \mathbb{C}^*,
    \end{equation}    
    and takes the form 
\begin{equation} \label{eq:biratmapautoqarb}
        \begin{aligned}
        \varphi : (\mathbb{P}^1)^{\times (s+1)}&\dashrightarrow (\mathbb{P}^1)^{\times (s+1)},\\
         \left(
\begin{array}{c}
x_1\\
x_2\\
x_3\\
\vdots\\
x_{s}\\
x_{s+1}
\end{array}\right)
&\mapsto 
\left(
\begin{array}{c}
x_{s+1} + \frac{a}{x_1} - \frac{a}{x_{s}}\\
x_1\\
x_2\\
\vdots\\
x_{s-1}\\
x_{s}
\end{array}\right).
        \end{aligned}
    \end{equation}
In this section we will establish the following.

\begin{theorem} \label{prop:pseudoautomorphism}
    The birational map $\varphi$ in \eqref{eq:biratmapautoqarb} admits a modification through blowups to a pseudo-automorphism. 
    That is, there is a smooth rational variety $X$ of dimension $s+1$ and a birational morphism 
    $$ \pi : X \longrightarrow (\BP^1)^{\times (s+1)},$$
    such that $\widetilde{\varphi}$ defined by the following commutative diagram 
    \begin{equation}
        \begin{tikzcd}
            X \arrow[r, dashed, "\widetilde{\varphi}"] \arrow[d, "\pi"] & X \arrow[d,"\pi"]\\
            (\BP^1)^{\times(s+1)} \arrow[r,dashed,"\varphi"] &  (\BP^1)^{\times(s+1)}
        \end{tikzcd},
    \end{equation}
    is a pseudo-automorphism of $X$, and $\pi$ is the  composition of $7s+3$ blowups along smooth subvarieties of codimension either 2 or 3.
\end{theorem}
After choosing the appropriate sequence of blowups, \Cref{prop:pseudoautomorphism} is established by computations, mostly straightforwardly generalising those illustrated in \Cref{sec:pseudo-automorphisms2}.

\subsection{Divisorial contractions and singularity confinement.}

The singularity patterns of interest, i.e. those that involve divisorial contractions and obstruct pseudo-automorphism, are established in the following proposition, and generalise those identified for $s=2$ in \Cref{sec:pseudo-automorphisms2}.
Note that we include a pattern consisting of codimension 3 subvarieties, which will be blown up first, similarly to the preliminary blowup at the three points \eqref{eq:codim3centress=2} performed in \Cref{sec:pseudo-automorphisms2}.

\begin{proposition} \label{lem:singularitystructure}
    The singularity patterns relevant to the blowups performed to obtain $X$ in \Cref{prop:pseudoautomorphism} are as follows. 
\begin{description}
    \item[open pattern] Beginning with $\{x_1=0\}$ and ending at $\{x_{s+1}=0\}$, this consists of the following sequence of subvarieties of $(\BP^1)^{\times(s+1)}$, containing $2s$ subvarieties of codimension greater than 1:
    \begin{equation}
    \begin{gathered}
        \{x_1=0\} \to 
        \{x_1=\infty,x_2=0\} \to
        \{x_2=\infty,x_3=0\} \to \cdots\to
        \{x_{s-1}=\infty,x_s=0\} \to\\
        \
        \{x_{1}=\infty,x_s=\infty, x_{s+1}=0\} \to
        \{x_{1}=0,x_2=\infty, x_{s+1}=\infty\} \\\
        \to 
        \{x_2=0,x_{3}=\infty\} \to 
        \{x_3=0,x_{4}=\infty\}\to \cdots \to\{x_{s}=0,x_{s+1}=\infty\}\to\{x_{s+1}=0\}.
    \end{gathered}
    \end{equation}
    \item[cyclic pattern] Beginning with $\{x_s=0\}$, passing through a number of subvarieties of codimension greater than one, before arriving at $\{x_2=0\}$ then ending by returning to $\{x_s=0\}$ after $s-2$ further iterations, this consists of the following sequence of subvarieties of $(\BP^1)^{\times (s+1)}$, in which $s+1$ are of codimension greater than 1:
    \begin{equation}
        \begin{gathered}
            \{x_s=0\} \to 
            \{x_1=\infty, \,x_{s+1}=0\} \to \{x_2=\infty, \,x_1x_{s+1}+a=0\} \\
             \to
            \{x_3=\infty, \,x_1x_{s+1}+a=0\}\to
            \cdots
            \to
            \{x_{s}=\infty, \,x_1x_{s+1}+a=0\} \\
            \to
            \{x_1=0,\,x_{s+1}=\infty\} \to 
            \{x_2=0\}\to\{x_3=0\}\to \dots\to \{x_{s}=0\}
        \end{gathered}
    \end{equation}
\end{description}
    \par\smallskip\noindent
    Besides these there is also a {\rm\bf sequence of subvarieties of codimension three} that are convenient to blow up first en route to achieving a pseudo-automorphism, and which consist of the following sequence of $s+1$ subvarieties of $(\BP^1)^{\times(s+1)}$:
    \begin{equation}
    \begin{gathered}
        \{x_1=\infty, \,x_s=\infty,x_{s+1}=0\} \to 
        \{x_1=0,\, x_2=\infty,\, x_{s+1}=\infty\} \to
        \{x_1=\infty, \, x_2 = 0,x_{3}=\infty\} \to\\
        \{x_2=\infty, \, x_3 = 0,\, x_{4}=\infty\} \to\cdots \to 
        \{x_{s-2}=\infty, \, x_{s-1}=0, \, x_{s}=\infty\}\\
        \to 
        \{x_{s-1}=\infty, \, x_{s}=0, \, x_{s+1}=\infty\}\to\{x_1=\infty, \,x_s=\infty, \, x_{s+1}=0\}.
    \end{gathered}
    \end{equation}
\end{proposition}
\begin{proof}
    Identifying $\{x_1=0\}$ and $\{x_s=0\}$ as the only divisors of $(\p^1)^{\times (s+1)}$ that are contracted by $\varphi$ to subvarieties of higher codimension is done by direct inspection of the map in the relevant charts.
    Computation of the orbits of these under iteration of the map is also performed directly, except for those subvarieties contained in the indeterminate locus of $\varphi$  
    $$ \operatorname{Ind} (\varphi) = \{ x_1=0,\, x_s=0\} \cup  \{ x_1=0, \,x_{s+1}=\infty\} \cup \{x_s = 0,\,x_{s+1}=\infty \}. $$
    For these, confirmation of the respective patterns follows from the blowups that are performed below. 
    
\end{proof}

\subsection{Sequence of blowups and modification to a pseudo-automorphism.}

We will establish \Cref{prop:pseudoautomorphism} by a computation in several steps.
As in \Cref{sec:pseudo-automorphisms2} we first give the centres of the sequence of blowups performed to obtain $X$, according to which singularity pattern they correspond to.
Throughout this section we will present computations similarly to how this was done in \Cref{sec:pseudo-automorphisms2}, as summarised in Notation \ref{not:barsandequalities}. In particular, we will write relations between coordinates under blowup projections using equalities, use bars to denote coordinates for the target copy of $X$, and write relations between domain and target coordinates under $\widetilde{\varphi}$ using equalities.

\begin{description}
\item[preliminary blowups along codimension 3 centres]
Shown in \cref{fig:codim3patternexcdivq}.
For each $\ell=1,\dots,s+1$, a codimension 3 subvariety $\mathrm{V}_{G_{\ell}}$ is blown up with exceptional divisor $G_{\ell}$, given by 
\begin{equation}
\begin{aligned}
    \mathrm{V}_{G_{1}} &= \{ x_{s+1}= \infty ,\,x_{1}=0, \, x_{2}=\infty \}= \{ X_{s+1}= 0 ,\,x_{1}=0, \, X_{2}= 0\}, \\
    \mathrm{V}_{G_{\ell}} &= \{ x_{\ell - 1}= \infty ,\,x_{\ell}=0, \, x_{\ell+1}=\infty \}= \{ X_{\ell - 1}= 0 ,\,x_{\ell}=0, \, X_{\ell+1}=0\}, \quad \ell=2,\dots,s,\\
    \mathrm{V}_{G_{s+1}} &= \{ x_{s}=\infty,\, x_{s+1}= 0 ,\,x_{1}=\infty \}= \{ X_{s}=0,\, x_{s+1}= 0 ,\,X_{1}=0 \}.
\end{aligned}
\end{equation}  
 We introduce three charts to cover each $G_{\ell}$, which involve new coordinates $(r_{1,\ell},s_{1,\ell},t_{1,\ell})$, $(r_{2,\ell},s_{2,\ell},t_{2,\ell})$, $(r_{3,\ell},s_{3,\ell},t_{3,\ell})$ related to those for $(\p^1)^{\times (s+1)}$ under the blowup by 
 \begin{equation}
    \begin{aligned}
    X_{\ell-1} &= r_{1,\ell}t_{1,\ell}  =  r_{2,\ell}t_{2,\ell} = t_{3,\ell} ,  \\
    x_{\ell} &= s_{1,\ell}t_{1,\ell}    = t_{2,\ell}= r_{3,\ell}t_{3,\ell} , \\
    X_{\ell+1} &=  t_{1,\ell}= s_{2,\ell}t_{2,\ell} = s_{3,\ell}t_{3,\ell},
    \end{aligned}
    \qquad \ell=1,\dots,s+1,
 \end{equation}
with the convention that $X_{0}=X_{s+1}$ and $X_{s+2}=X_1$.

\item[cyclic pattern] Shown in \cref{fig:cyclicpatternexcdivq}.
For each $k = 1,\dots,s+1$, we blow up along a subvariety of codimension 2 leading to an exceptional divisor $F_k^{(1)}$, and then blow up along a subvariety of codimension 2 contained in $F_k^{(1)}$, leading to an exceptional divisor $F_k^{(2)}$. 
The centres are specified in \cref{eq:blowupcentresF} below.
We introduce charts to cover the exceptional divisors associated to these blowups according to the convention in \cref{def:blowupandchartscodim}, which involve the new coordinates $\tilde{u}_{j}^{(1)},\tilde{v}_{j}^{(1)},\tilde{U}_{j}^{(1)},\tilde{V}_{j}^{(1)}$ for the blowup leading to $F_j^{(1)}$ and $\tilde{u}_{j}^{(2)},\tilde{v}_{j}^{(2)},\tilde{U}_{j}^{(2)},\tilde{V}_{j}^{(2)}$ for the blowup leading to $F_j^{(2)}$.
\begin{equation} \label{eq:blowupcentresF}
    \begin{aligned}
        \mathrm{V}_{F_1^{(1)}}: &\left\{ r_{3,s+1}=\frac{x_{s+1}}{X_s} =0, \, s_{3,s+1}= \frac{X_{1}}{X_s}=0 \right\} 
        &&\leftarrow \quad 
        \mathrm{V}_{F_1^{(2)}} : \left\{ \tilde{u}_{1}^{(1)} = \frac{r_{3,s+1}}{s_{3,s+1}} = -a , \,\tilde{v}_1^{(1)} = s_{3,s+1} = 0\right\}, \\
        \mathrm{V}_{F_k^{(1)}}: &\left\{ X_k  = 0, \, x_1 x_{s+1}+ a =0 \right\} 
        &&\leftarrow \quad 
        \mathrm{V}_{F_k^{(2)}} : \left\{ \tilde{U}_{k}^{(1)} = \frac{x_1x_{s+1}+a}{X_k} = 0 , \tilde{V}_k^{(1)} = X_k = 0\right\}, \\
        & && \qquad \text{ for } k=2,\dots, s,\\
        \mathrm{V}_{F_{s+1}^{(1)}}:
&\left\{
r_{1,1}=\frac{X_{s+1}}{X_2}=0,\,
s_{1,1}=\frac{x_1}{X_2}=0
\right\},
        &&\leftarrow \quad 
        \mathrm{V}_{F_{s+1}^{(2)}}:
\left\{
\tilde{U}_{s+1}^{(1)}
=\frac{s_{1,1}}{r_{1,1}}=-a,\,
\tilde{V}_{s+1}^{(1)}=r_{1,1}=0
\right\}.
    \end{aligned}
\end{equation}

\item[open pattern] Shown in \cref{fig:openpatternexcdivq}. 
For each $j=1,\dots,{2s}$, we blow up along a subvariety of codimension 2 leading to exceptional divisor $E_j^{(1)}$, and then blow up along a subvariety of codimension 2 contained in $E_j^{(1)}$, leading to exceptional divisor $E_j^{(2)}$. 
The centres are given by 
\begin{equation} \label{eq:blowupcentresE}
    \begin{aligned}
        \mathrm{V}_{E_j^{(1)}}: &\left\{ r_{1,j+1}=\frac{X_{j}}{X_{j+2}} = 0, \, s_{1,j+1}=\frac{x_{j+1}}{X_{j+2}}=0 \right\}
        &&\leftarrow \quad 
        \mathrm{V}_{E_j^{(2)}} : \left\{ U_{j}^{(1)} = \frac{s_{1,j+1}}{r_{1,j+1}} = a , \,V_j^{(1)} = r_{1,j+1} = 0\right\}, \\
        & &&\quad \text{ for }j=1,\dots, s-1,\\
       \mathrm{V}_{E_s^{(1)}}: &\left\{ s_{1,s+1} +a=0, \, t_{1,s+1}=0 \right\} \subset G_{s+1} 
        &&\leftarrow \quad 
        \mathrm{V}_{E_s^{(2)}} : \left\{ r_{1,s+1}+1= 0,\, v_{s}^{(1)} = t_{1,s+1} = 0\right\}, \\
        \mathrm{V}_{E_{s+1}^{(1)}}: &\left\{ r_{3,1}+a=0,\,t_{3,1}=0 \right\} \subset G_1 
        &&\leftarrow \quad 
        \mathrm{V}_{E_{s+1}^{(2)}} : \left\{ s_{3,1}+1  = 0 , \,v_{s+1}^{(1)} = t_{3,1} = 0\right\}, \\
        \mathrm{V}_{E_{s+j}^{(1)}}: &\left\{ r_{3,j}= \frac{x_j}{X_{j-1}} = 0, \, s_{3,j}= \frac{X_{j+1}}{X_{j-1}} =0 \right\}
        &&\leftarrow \quad 
        \mathrm{V}_{E_{s+j}^{(2)}} : \left\{ u_{s+j}^{(1)} = \frac{r_{3,j}}{s_{3,j}} = a , v_{s+j}^{(1)} = s_{3,j} = 0\right\}, \\
        & &&\quad \text{ for }j=2,\dots, s.
        \end{aligned}
\end{equation}
\end{description}

\begin{figure}[htb]

\makebox[\textwidth][c]{
\setlength{\arraycolsep}{1pt}
\(\displaystyle
\underset{
\begin{tikzcd}
    G_1 -E_{s+1}^{(1)}
\end{tikzcd}
}
{    \left(\begin{array}{c}
0\\
\infty\\
*\\
\cdot\\
*\\
\infty
\end{array}\right) 
}
\to 
\underset{
\begin{tikzcd}
    \quad G_2^{ {\color{white}(1)}}
\end{tikzcd}
}
{    \left(\begin{array}{c}
\infty\\
0\\
\infty\\
*\\
\cdot\\
*
\end{array}\right) 
}
\to 
\underset{
\begin{tikzcd}
    \quad G_3^{ {\color{white}(1)}}
\end{tikzcd}
}
{    \left(\begin{array}{c}
*\\
\infty\\
0\\
\infty\\
*\\
\cdot
\end{array}\right) 
}
\to 
\cdots
\to 
\underset{
\begin{tikzcd}
    \quad G_{s-1}^{ {\color{white}(1)}}
\end{tikzcd}
}
{    \left(\begin{array}{c}
\cdot\\
*\\
\infty\\
0\\
\infty\\
*
\end{array}\right) 
}
\to
\underset{
\begin{tikzcd}
    \quad G_{s}^{ {\color{white}(1)}}
\end{tikzcd}
}
{    \left(\begin{array}{c}
*\\
\cdot\\
*\\
\infty\\
0\\
\infty
\end{array}\right) 
}
\to
\underset{
\begin{tikzcd}
    G_{s+1} - E_{s}^{(1)}
\end{tikzcd}
}
{    \left(\begin{array}{c}
\infty\\
*\\
\cdot\\
*\\
\infty\\
0
\end{array}\right) 
}
\)
}
\caption{Codimension three pattern and exceptional divisors for $s\geq 3$.  }
\label{fig:codim3patternexcdivq}
\end{figure}

\begin{figure}[htb]
\makebox[1\textwidth][c]{%
\resizebox{1.15\textwidth}{!}{
\setlength{\arraycolsep}{1pt}
    \(\displaystyle
\underset{
\begin{tikzcd}
H_s  - E_{s-1}^{(1)}-E_{2s}^{(1)}- G_s
\end{tikzcd}
}{\left(
\begin{array}{c}
*\\
\cdot\\
\cdot \\
* \\
0\\
*
\end{array}\right)
}
\to
\underset{
\begin{tikzcd}
F_1^{(2)} \arrow[d]\\
F_1^{(1)} -F_1^{(2)}
\end{tikzcd}
}{\left(
\begin{array}{c}
\infty\\
*\\
\cdot\\
\cdot \\
*\\
0
\end{array}\right)
}
\to
\underset{
\begin{tikzcd}
F_2^{(2)} \arrow[d]\\
F_2^{(1)}-F_2^{(2)} 
\end{tikzcd}
}{\left(
\begin{array}{c}
-a/u\\
\infty\\
*\\
\cdot\\
* \\
u
\end{array}\right)
}
\to
\underset{
\begin{tikzcd}
F_3^{(2)} \arrow[d]\\
F_3^{(1)} -F_3^{(2)}
\end{tikzcd}
}{\left(
\begin{array}{c}
-a/u'\\
*\\
\infty\\
\cdot\\
* \\
u'
\end{array}\right)
}
\to
\cdots
\to
\underset{
\begin{tikzcd}
F_{s {\color{white} +1}}^{(2)} \arrow[d]\\
F_{s {\color{white} +1}}^{(1)} - F_{s {\color{white} +1}}^{(2)}
\end{tikzcd}
}{\left(
\begin{array}{c}
-a/u''\\
*\\
\cdot\\
* \\
\infty\\
u''
\end{array}\right)
}
\to
\underset{
\begin{tikzcd}
F_{s+1}^{(2)} \arrow[d]\\
F_{s+1}^{(1)} - F_{s+1}^{(2)}
\end{tikzcd}
}{\left(
\begin{array}{c}
0\\
*\\
\cdot\\
\cdot \\
*\\
\infty
\end{array}\right)
}
\to
\underset{
\begin{tikzcd}
H_2  - E_{1}^{(1)}-E_{s+2}^{(1)}- G_2
\end{tikzcd}
}{\left(
\begin{array}{c}
*\\
0\\
*\\
\cdot \\
\cdot \\
*
\end{array}\right)
}
\)
}
}
\caption{Cyclic pattern and corresponding exceptional divisors for $s\geq 3$.}
\label{fig:cyclicpatternexcdivq}
\end{figure}

\begin{figure}[htb]
\hskip-1.0cm
\makebox[1\textwidth][c]{%
\resizebox{1.25\textwidth}{!}{
\setlength{\arraycolsep}{1pt}
    \(\displaystyle
\underset{
\begin{tikzcd}
H_1  - F_{s+1}^{(1)}- G_1
\end{tikzcd}
}{\left(
\begin{array}{c}
0\\
*\\
\cdot\\
\cdot \\
\cdot \\
*
\end{array}\right)
}
\to
\underset{
\begin{tikzcd}
    E_1^{(2)} \arrow[d]\\
    E_1^{(1)}-E_1^{(2)}
\end{tikzcd}
}{
\left(
\begin{array}{c}
\infty\\
0\\
*\\
\cdot\\
\cdot\\
*
\end{array}\right)
}
\to 
\underset{
\begin{tikzcd}
    E_2^{(2)} \arrow[d]\\
    E_2^{(1)}-E_2^{(2)}
\end{tikzcd}
}
{\left(
\begin{array}{c}
*\\
\infty\\
0\\
*\\
\cdot\\
*
\end{array}\right)
}
\to 
\cdots
\to 
\underset{
\begin{tikzcd}
    E_{s-1}^{(2)} \arrow[d]\\
    E_{s-1}^{(1)}-E_{s-1}^{(2)}
\end{tikzcd}
}
{\left(
\begin{array}{c}
*\\
\cdot\\
*\\
\infty\\
0\\
*
\end{array}\right)
}
\to 
\underset{\begin{tikzcd}
    E_{s{\color{white} +1}}^{(2)}\arrow[d]\\
    E_{s{\color{white} +1}}^{(1)}-E_{s{\color{white} +1}}^{(2)}\arrow[d]\\
    G_{s+1}-E_{s{\color{white} +1}}^{(1)} 
\end{tikzcd}
}
{\left(
\begin{array}{c}
\infty\\
*\\
\cdot\\
*\\
\infty\\
0
\end{array}\right)
}
\to 
\underset{\begin{tikzcd}
    E_{s+1}^{(2)}\arrow[d]\\
    E_{s+1}^{(1)}-E_{s+1}^{(2)} \arrow[d]\\
        G_{1}-E_{s+1}^{(1)} 
\end{tikzcd}
}
{\left(
\begin{array}{c}
0\\
\infty\\
*\\
\cdot\\
*\\
\infty
\end{array}\right)
}
\to 
\underset{
\begin{tikzcd}
    E_{s+2}^{(2)} \arrow[d]\\
    E_{s+2}^{(1)}- E_{s+2}^{(2)}
\end{tikzcd}
}
{
\left(
\begin{array}{c}
*\\
0\\
\infty\\
*\\
\cdot\\
*
\end{array}\right)
}
\to 
\cdots
\to
\underset{
\begin{tikzcd}
    E_{2s-1}^{(2)}\arrow[d] \\
    E_{2s-1}^{(1)}-E_{2s-1}^{(2)}
\end{tikzcd}
}
{\left(
\begin{array}{c}
*\\
\cdot\\
*\\
0\\
\infty\\
*
\end{array}\right)
}
\to 
\underset{
\begin{tikzcd}
    E_{2s}^{(2)}\arrow[d] \\
    E_{2s}^{(1)}- E_{2s}^{(2)}\\
\end{tikzcd}
}
{
\left(
\begin{array}{c}
*\\
\cdot\\
\cdot\\
*\\
0\\
\infty
\end{array}\right)
}
\to 
\underset{
\begin{tikzcd}
H_{s+1}  - F_{1}^{(1)}- G_{s+1}
\end{tikzcd}
}{\left(
\begin{array}{c}
*\\
\cdot\\
\cdot\\
\cdot\\
*\\
0
\end{array}\right)
}
\)
}
}
\caption{Open pattern and corresponding exceptional divisors for $s\geq 3$.
}
\label{fig:openpatternexcdivq}
\end{figure}

\begin{lemma} \label{lem:codim3pattern}
    After the blowups of the codimension 3 subvarieties appearing in the pattern shown in \cref{fig:codim3patternexcdivq} with exceptional divisors $G_{\ell}$, $\ell=1,\dots,s+1$, the lift of $\varphi$ induces birational maps 
    $$ G_1 -E_{s+1}^{(1)}\dashrightarrow G_2 \dashrightarrow G_3\dashrightarrow\cdots\dashrightarrow G_{s} \dashrightarrow G_{s+1}-E_s^{(1)} \dashrightarrow G_1-E_{s+1}^{(1)}.$$
    
\end{lemma}
\begin{proof}
To show $G_1 -E_{s+1}^{(1)}\dashrightarrow G_2$, we consider the map in coordinates $(r_{1,1},s_{1,1},t_{1,1},x_3,\dots,x_{s})$ for the domain and $(\bar{r}_{1,2},\bar{s}_{1,2},\bar{t}_{1,2},\bar{x}_4,\dots,\bar{x}_{s+1})$ for the target copy of $X$, in which $G_1-E_{s+1}^{(1)}$ (the strict transform of $G_1$, since $\mathrm{V}_{E_{s+1}^{(1)}}$ is contained in $G_1$) is given by $t_{1,1}=0$ and $G_2$ is given by $\bar{t}_{1,2}=0$, respectively.
This gives 
$$ \bar{r}_{1,2}= \frac{x_s r_{1,1}s_{1,1}}{a x_s r_{1,1}+x_s s_{1,1} - a r_{1,1}s_{1,1}t_{1,1}}, \quad 
\bar{s}_{1,2}= s_{1,1}, \quad
\bar{t}_{1,2}=t_{1,1},\quad 
\bar{x}_4 = x_3, \dots,
\bar{x}_{s+1}=x_{s},$$
and we see that the induced map is birational by restricting to $t_{1,1}=0$. 
For $\ell=2,\dots,s-1$, the mapping is shown trivially to induce birational maps $G_{\ell} \dashrightarrow G_{\ell+1}$,  since $\bar{x}_{i}=x_{i-1}$ for $i=2,\dots,s+1$. 
To show $G_{s+1}-E_s^{(1)}\dashrightarrow G_1-E_{s+1}^{(1)}$, one works in the coordinates $(r_{1,s+1},s_{1,s+1},t_{1,s+1},x_2,\dots,x_{s-1})$ for the domain and $(\bar{r}_{1,1},\bar{s}_{1,1},\bar{t}_{1,1},\bar{x}_3,\dots,\bar{x}_{s})$ for the target copy of $X$, and computes similarly. A similar check establishes $G_s\dashrightarrow G_{s+1}-E_s^{(1)}$.
\end{proof}

\begin{lemma}[start of the open pattern] \label{lem:startofopenpattern}
    The strict transform of $\{x_1=0\}$ is birationally mapped by $\widetilde{\varphi}$ to the exceptional divisor $E_1^{(2)}$.
\end{lemma}
\begin{proof}
    In coordinates $u_1^{(2)},v_1^{(2)},t_{1,2},x_3,\dots,x_s$, defined under the relevant blowup projections by   
    $$ u_1^{(2)} = \frac{U_1^{(1)}-a}{V_1^{(1)}} = \frac{s_{1,2}-a}{r_{1,2}} = 
    \frac{x_2-aX_3}{X_1}, \quad v_1^{(2)}=V_1^{(1)} = r_{1,2}= \frac{X_{1}}{X_3}, \quad t_{1,2}=X_{3},$$ 
    the exceptional divisor $E_1^{(2)}$ is given locally by $v_{1}^{(2)}=0$. 
    Using these coordinates for the target copy of $X$, the map $\widetilde{\varphi}$ takes the form
    $$ \bar{u}_{1}^{(2)} = \frac{(x_s x_{s+1}-a) ( a x_s - a x_1+ x_1 x_s x_{s+1})}{x_2x_s^2}, \quad \bar{v}_{1}^{(2)} = \frac{x_1x_2x_s}{a x_s -ax_1+ x_1 x_s x_{s+1}}, \quad \bar{t}_{1,2}= \frac{1}{x_2},$$
    along with $\bar{x}_i=x_{i-1}$ for $i=3,\dots, s+1$.
   Setting $x_1=0$ leads to  
   $$ \bar{u}_{1}^{(2)}|_{x_1=0} = \frac{a(x_s x_{s+1}-a) }{x_2x_s}, \quad \bar{v}_{1}^{(2)}|_{x_1=0} = 0, \quad \bar{t}_{1,2}= \frac{1}{x_2}, \quad \bar{x}_3|_{x_1=0}=x_2, \quad \dots \quad \bar{x}_{s+1}|_{x_1=0}=x_{s},$$
   from which we see that the strict transform of $\{x_1=0\}$ is mapped birationally to $E_1^{(2)}$ as claimed.
\end{proof}

\begin{lemma}[exceptional divisors in the open pattern] \label{lem:middleofopenpattern}
    $\widetilde{\varphi}$ induces birational maps 
    $E_j^{(2)}\dashrightarrow E_{j+1}^{(2)}$ and $E_{j}^{(1)}-E_j^{(2)}\dashrightarrow E_{j+1}^{(1)}-E_{j+1}^{(2)}$, for $j=1,\dots,2s-1$.
\end{lemma} 
\begin{proof}
    The claim regarding birational maps $E_j^{(2)}\dashrightarrow E_{j+1}^{(2)}$ for $j=1,\dots,s-2$ follows from direct computation of the map $\widetilde{\varphi}$ in the chart $(x_1,\dots, x_{j-1},u_j^{(2)}, v_j^{(2)},t_{1,j+1},x_{j+3},\dots,x_{s+1})$ for the domain copy of $X$, where 
    \begin{equation}
        \begin{aligned}
            u_{j}^{(2)} &= \frac{U_j^{(1)}-a}{V_j^{(2)}} = \frac{s_{1,j+1}-ar_{1,j+1}}{r_{1,j+1}^2} 
            =\frac{X_{j+2}(x_{j+1} -a X_{j})}{X_{j}^2}, \\ 
    v_{j}^{(2)} &= V_j^{(2)}= r_{1,j+1} = \frac{X_{j}}{X_{j+2}}, \qquad
    t_{1,j+1} =X_{j+2},
        \end{aligned}
    \end{equation} 
     and 
    the similarly defined chart involving coordinates $\bar{u}_{j+1}^{(2)},\bar{v}_{j+1}^{(2)},\bar{t}_{1,j+2}$
    for the target.
    The claim regarding $E_{j}^{(1)}-E_j^{(2)}\dashrightarrow E_{j+1}^{(1)}-E_{j+1}^{(2)}$ for the same range $j=1,\dots,s-2$ follows from direct computation in coordinates 
    $(x_1,\dots, x_{j-1},U_j^{(1)}, V_j^{(1)},t_{1,j+1},x_{j+3},\dots,x_{s+1})$ 
    for the domain and 
    $(\bar{x}_1,\dots, \bar{x}_{j},\bar{U}_{j+1}^{(1)}, \bar{V}_{j+1}^{(1)},\bar{t}_{1,j+2},\bar{x}_{j+4},\dots,\bar{x}_{s+1})$
    for the target.

    The computations establishing  $E_{j}^{(1)}-E_j^{(2)}\dashrightarrow E_{j+1}^{(1)}-E_{j+1}^{(2)}$ and $E_j^{(2)}\dashrightarrow E_{j+1}^{(2)}$ for $j=s+2,\dots,2s-1$ are completely analogous, with the appropriate choices of charts in which to write the map, based on the centres given in \cref{eq:blowupcentresE}.
    It remains to consider the middle of the open pattern, where the blowups leading to $E_s^{(1)}$ and $E_{s+1}^{(1)}$ are along centres contained in $G_{s+1}$ and $G_{1}$ respectively. 
    The birational maps $E_{s-1}^{(1)}-E_{s-1}^{(2)}\dashrightarrow E_s^{(1)}-E_s^{(2)}$ and $E_{s-1}^{(2)}\dashrightarrow E_s^{(2)}$ are  established using first the chart with coordinates $(x_1,\dots,x_{s-2},U_{s-1}^{(1)},V_{s-1}^{(1)},t_{1,s})$ in the domain and  $(\bar{u}_{s}^{(1)},\bar{v}_{s}^{(1)},\bar{r}_{1,s+1} , \bar{x}_2,\dots,\bar{x}_{s-1})$, where  
    \begin{gather*}
        U_{s-1}^{(1)}= \frac{s_{1,s}}{r_{1,s}}=\frac{x_s}{X_{s-1}}, \quad V_{s-1}^{(1)}= r_{1,s}=\frac{X_{s-1}}{X_{s+1}}, \quad t_{1,s}= X_{s+1},\\
        \bar{u}_{s}^{(1)} = \frac{\bar{s}_{1,s+1}+a}{\bar{t}_{1,s+1}} = \frac{\bar{x}_{s+1}+a \bar{X}_1}{\bar{X}_1^2}, \quad \bar{v}_{s}^{(1)} = \bar{t}_{1,s+1} = \bar{X}_1, \quad \bar{r}_{1,s+1} = \frac{\bar{X}_s}{\bar{X}_1},
    \end{gather*} 
 and then the chart with coordinates $(x_1,\dots,x_{s-2},u_{s-1}^{(2)},v_{s-1}^{(2)},t_{1,s})$ for the domain and  $(\bar{u}_{s}^{(2)},\bar{v}_{s}^{(2)},$ $\bar{u}_{s}^{(1)} , \bar{x}_2,\dots,\bar{x}_{s-1})$ for the target, where 
    \begin{gather*}
        u_{s-1}^{(2)}= \frac{U_{s-1}^{(1)}-a}{V_{s-1}^{(1)}}, \quad v_{s-1}^{(2)}= V_{s-1}^{(1)}, \quad 
        \bar{u}_{s}^{(2)} = \frac{\bar{r}_{1,s+1}+1}{\bar{v}_s^{(1)}}, \quad \bar{v}_{s}^{(2)} =\bar{v}_s^{(1)} .
    \end{gather*} 
    For example, in the latter computation we find that under the map
    \begin{equation*}
        \bar{u}_s^{(2)}|_{v_{s-1}^{(2)}=0} = - \frac{a}{x_1} - \frac{a+u_{s-1}^{(2)}}{a t_{1,s}} , 
        \quad
        \bar{v}_s^{(2)}|_{v_{s-1}^{(2)}=0} =0 ,
        \quad
        \bar{u}_s^{(1)}|_{v_{s-1}^{(2)}=0} =- a \left(\tfrac{a}{x_1}+\tfrac{1}{t_{1,s}}\right),
    \end{equation*}
    and see the induced birational map $E_{s-1}^{(2)} \dashrightarrow E_s^{(2)}$.
    The computations establishing the successive birational maps $E_s^{(1)}-E_s^{(2)} \dashrightarrow E_{s+1}^{(1)}-E_{s+1}^{(2)}\dashrightarrow E_{s+2}^{(1)}-E_{s+2}^{(2)}$ and $E_{s-1}^{(2)}\dashrightarrow E_s^{(2)} \dashrightarrow E_{s+1}^{(2)}\dashrightarrow E_{s+2}^{(2)}$ are analogous, and this completes the proof.
    
\end{proof}

\begin{lemma}[end of the open pattern]\label{lem:endofopenpattern}
    $\widetilde{\varphi}$ induces a birational map from $E_{2s}^{(2)}$ to the strict transform of $\{x_{s+1}=0\}$. Further, $\widetilde{\varphi}$ induces a birational map $E_{2s}^{(1)}-E_{2s}^{(2)}\to F_1^{(1)}-F_1^{(2)}$.
\end{lemma}

\begin{proof}
    The former claim follows from computation in coordinates $({x}_1,\dots, {x}_{s-2},u_{2s}^{(2)},v_{2s}^{(2)},t_{3,s})$ for the domain copy of $X$, where 
    $$ u_{2s}^{(2)}  = \frac{u_{2s}^{(1)}-a}{v_{2s}^{(1)}} = \frac{r_{3,s} -a s_{3,s}}{s_{3,s}^2} = \frac{x_s/X_{s-1} - a X_{s+1}/X_{s-1}}{X_{s+1}^2/X_{s-1}^2}, \quad v_{2s}^{(2)} = v_{2s}^{(1)}= s_{3,s},\quad t_{3,s} = X_{s-1},$$
    and coordinates $(\bar{x}_1,\dots,\bar{x}_{s+1})$ for the target. In particular this gives
    \begin{equation*}
        \bar{x}_{s}|_{v_{2s}^{(2)}=0} = \frac{1}{t_{3,s}}, \quad 
        \bar{x}_{s+1}|_{v_{2s}^{(2)}=0} = 0, \quad 
        \bar{x}_{1}|_{v_{2s}^{(2)}=0}=\frac{a^2 t_{3,s}+ x_1 u_{2s}^{(2)}}{a x_1 t_{3,s}}.
    \end{equation*}
    The latter claim is established using coordinates $(x_1,\dots, x_{s-2},u_{2s}^{(1)},v_{2s}^{(1)},t_{3,s})$ for the domain copy of $X$ and $(\bar{x}_2,\dots,\bar{x}_{s-1},\bar{\tilde{u}}_1^{(1)},\bar{\tilde{v}}_1^{(1)},\bar{t}_{3,s+1})$
    for the target in order to see $F_1^{(1)}-F_1^{(2)}$, where 
    $$ \bar{\tilde{u}}_1^{(1)} = \frac{\bar{r}_{3,s+1}}{\bar{s}_{3,s+1}} = \frac{\bar{x}_{s+1}}{\bar{X}_1}, \quad 
    \bar{\tilde{v}}_1^{(1)} = \bar{s}_{3,s+1}= \frac{\bar{X}_1}{\bar{X}_s},\quad 
    \bar{t}_{3,s+1} = \bar{X}_s.$$
\end{proof}

The following three lemmas for the cyclic pattern are proved in the same way as \Cref{lem:startofopenpattern,lem:middleofopenpattern,lem:endofopenpattern}, by computing in appropriate charts.
\begin{lemma}[start of the cyclic pattern] \label{lem:startofcyclicpattern}
 The strict transform of $\{x_s=0\}$ is birationally mapped by $\widetilde{\varphi}$ to the exceptional divisor $F_1^{(2)}$.
 \end{lemma}

\begin{lemma}[exceptional divisors in the cyclic pattern]\label{lem:middleofcyclicpattern}
    $\widetilde{\varphi}$ induces birational maps 
    $F_k^{(2)}\dashrightarrow F_{k+1}^{(2)}$ and $F_{k}^{(1)}-F_k^{(2)}\dashrightarrow F_{k+1}^{(1)}-F_{k+1}^{(2)}$, for $k=1,\dots,s$.
\end{lemma}

\begin{lemma}[exiting the exceptional locus in the cyclic pattern]\label{lem:endofcyclicpattern}
$\widetilde{\varphi}$ induces a birational map from $F_{s+1}^{(2)}$ to the strict transform of $\{x_{2}=0\}$. Further, $\widetilde{\varphi}$ induces a birational map $F_{s+1}^{(1)}-F_{s+1}^{(2)}\dashrightarrow E_1^{(1)}-E_1^{(2)}$.
\end{lemma}

Combining \Cref{lem:codim3pattern,lem:startofopenpattern,lem:middleofopenpattern,lem:endofopenpattern,lem:startofcyclicpattern,lem:middleofcyclicpattern,lem:endofcyclicpattern} with the identification of all divisorial contractions in \Cref{lem:singularitystructure} is sufficient to establish \Cref{prop:pseudoautomorphism}.

\subsection{Induced action on cohomology and degree growth}
The smooth rational $(s+1)$-fold $X$ has 
\begin{equation} \label{eq:picX}
    H^2(X,\BZ) \cong \bigoplus_{i=1}^{s+1}\BZ H_i \oplus \bigoplus_{j=1}^{2s} \BZ E_j^{(1)}\oplus \bigoplus_{j=1}^{2s} \BZ E_j^{(2)}\oplus \bigoplus_{k=1}^{s+1} \BZ F_k^{(1)}\oplus \bigoplus_{k=1}^{s+1} \BZ F_k^{(2)}\oplus \bigoplus_{{\ell}=1}^{s+1} \BZ G_{\ell}.
\end{equation}
The action induced by $\widetilde{\varphi}$ on $H^2(X,\BZ)$ is as follows and will  be used to prove that the degree growth of the map is quadratic.

\begin{proposition}\label{prop:pushforwardqgen}
    The pseudo-automorphism $\widetilde{\varphi}$ induces via pushforward the action on $H^2(X,\BZ)$ defined by
    \begin{equation}
        \widetilde{\varphi}_* : \left\{
        \begin{aligned}
        H_{i} &\mapsto 
        H_{i+1}, \quad i=1,\dots,s,
         \\
        H_{s+1} &\mapsto H_{1}+ H_2 +H_{s+1}-E_{1}^{(1)} - E_1^{(2)}-E_s^{(1)} -F_{1}^{(1)}- F_1^{(2)} -G_2- G_{s+1}\\
          E_j^{(1)} &\mapsto E_{j+1}^{(1)},  \qquad        
          E_j^{(2)} \mapsto E_{j+1}^{(2)}, \qquad (j=1,\dots,2s-1),\\
          E_{2s}^{(1)} &\mapsto H_{s+1} - F_1^{(2)} - G_{s+1}, \qquad 
          E_{2s}^{(2)} \mapsto H_{s+1} - F_1^{(1)} - G_{s+1},\\
          F_k^{(1)} &\mapsto F_{k+1}^{(1)}, \qquad 
          F_k^{(2)} \mapsto F_{k+1}^{(2)}, \qquad (k=1,\dots,s), \\
          F_{s+1}^{(1)} &\mapsto H_2 - E_1^{(2)} - E_{s+2}^{(1)}-G_2, \qquad 
          F_{s+1}^{(2)} \mapsto H_2 - E_1^{(1)} - E_{s+2}^{(1)}-G_2,\\
          G_{1} &\mapsto G_2 + E_{s+2}^{(1)}, \qquad
          G_{\ell} \mapsto G_{\ell+1}, \qquad (\ell=2,\dots,s-1), \\
          G_{s} &\mapsto G_{s+1} - E_s^{(1)}, \qquad 
          G_{s+1} \mapsto G_1.
        \end{aligned}
        \right.
    \end{equation}  
\end{proposition}
\begin{proof}
    Since $\widetilde{\varphi}$ is a pseudo-automorphism, the action on $H^2(X,\BZ)$ is computed via images of prime divisors under $\varphi$, see \cref{lem:pushforward}.
    All the $\widetilde{\varphi}_*(E_j^{(2)})$, $\widetilde{\varphi}_*(F_k^{(2)})$, $\widetilde{\varphi}_*(G_{\ell})$ are computed according to their images determined in the proof of \cref{prop:pseudoautomorphism}.
    In particular we have from \cref{lem:middleofopenpattern,lem:middleofcyclicpattern} that
    \begin{equation*}
        \begin{aligned}
            E_j^{(1)}-E_j^{(2)} &\mapsto E_{j+1}^{(1)}-E_{j+1}^{(2)},\\
            E_j^{(2)} &\mapsto E_{j+1}^{(2)}, 
        \end{aligned}
        \qquad  \qquad 
        \begin{aligned}
            F_k^{(1)}-F_k^{(2)} &\mapsto F_{k+1}^{(1)}-F_{k+1}^{(2)},\\
            F_k^{(2)} &\mapsto F_{k+1}^{(2)}, 
        \end{aligned}
    \end{equation*}
    for $j = 1,\dots, 2s-1,$  $k = 1,\dots, s.$
    This allows $\widetilde{\varphi}_*(E_j^{(1)})$, $j=1,\dots,2s-1$, and $\widetilde{\varphi}_*(F_k^{(1)})$, $k=1\dots,s$, to be deduced via linearity of $\widetilde{\varphi}_*$.
    To determine $\widetilde{\varphi}_*(E_{2s}^{(1)}), \widetilde{\varphi}_*(E_{2s}^{(2)})$, note that from \Cref{lem:endofopenpattern} we have that the image of the exceptional divisor $E_{2s}^{(2)}$ under $\widetilde{\varphi}$ is $H_{s+1} - F_1^{(1)} - G_{s+1}$ and that of $E_{2s}^{(1)}- E_{2s}^{(2)}$ is $F_1^{(1)}-F_1^{(2)}$.
    The images of hyperplane classes $H_{1},\dots,H_{s+1}$ can be obtained directly from computation of the classes of the images of generic representatives.
    This gives 
    $\widetilde{\varphi}_*(H_i)=H_{i+1}$, $ i=1,\dots,s.$
    Alternatively, special choices of hyperplanes can be used, for example the strict transform of $\{x_1=0\}$, which corresponds to $H_1-F_{s+1}^{(1)}-G_1$, is sent to the exceptional divisor $E_1^{(2)}$, which allows us to deduce $\widetilde{\varphi}_*(H_1)=H_2$.
    To compute $\widetilde{\varphi}_*(H_{s+1})$, we consider the strict transform of $\{x_{s+1}=\infty\}$, which  corresponds to $H_{s+1} - G_1-G_{s}-E_{2s}^{(1)} - F_{s+1}^{(1)}$. 
    This hypersurface is sent under $\varphi$ to the strict transform of $\{x_1=\infty\}$, which corresponds to $H_{1}-G_2-G_{s+1}-F_{1}^{(1)}-E_{1}^{(1)}$.
    Then we have 
    \begin{equation*}
        \begin{aligned}
        \widetilde{\varphi}_*(H_{s+1}) &= H_{1}-G_2-G_{s+1}-F_{1}^{(1)}-E_{1}^{(1)} +\widetilde{\varphi}_*(G_1)+ \widetilde{\varphi}_*(G_{s})+\widetilde{\varphi}_*(E_{2s}^{(1)}) + \widetilde{\varphi}_*(F_{s+1}^{(1)}) \\
        &= H_{1}+ H_2 +H_{s+1}-E_{1}^{(1)} - E_1^{(2)}-E_s^{(1)} -F_{1}^{(1)}- F_1^{(2)} -G_2- G_{s+1},   \\
        \end{aligned}
    \end{equation*}
    and the action of $\widetilde{\varphi}_*$ on all generators of $H^2(X,\BZ)$ has been established.
\end{proof}

\begin{proposition}
    The degree growth of the mapping $\varphi$ is quadratic.
\end{proposition}
\begin{proof}
    We will show that all eigenvalues of the matrix representing $\widetilde{\varphi}_*$ are roots of unity and that its Jordan form contains precisely one block of size greater than one, which is associated with the eigenvalue $1$ and is of size three.

    The rank of $H^2(X,\BZ)$ is $8s+4$, and we will first change basis from that shown in \cref{eq:picX}. 
    We will use the elements of the following three sequences of elements of $H^2(X,\BZ)$ that are periodic under $\widetilde{\varphi}_*$, where we indicate the length of each cycle:
\begin{equation}\label{eq:basiscyclic}
    \begin{aligned}
        &G_1-E_{s+1}^{(1)} 
    \xrightarrow{\widetilde{\varphi}_*} G_2 
     \xrightarrow{\widetilde{\varphi}_*} G_3  \xrightarrow{\widetilde{\varphi}_*} \cdots \xrightarrow{\widetilde{\varphi}_*} G_s  \xrightarrow{\widetilde{\varphi}_*} G_{s+1} - E_s^{(1)}
     \xrightarrow{\widetilde{\varphi}_*} G_1-E_{s+1}^{(1)} , \quad &&(\text{length }s+1)\\
    &F_1^{(1)} - F_1^{(2)} 
    \xrightarrow{\widetilde{\varphi}_*} F_2^{(1)} - F_2^{(2)} 
    \xrightarrow{\widetilde{\varphi}_*} \cdots
    \xrightarrow{\widetilde{\varphi}_*} F_{s+1}^{(1)} - F_{s+1}^{(2)} 
    && \\
    &\qquad \xrightarrow{\widetilde{\varphi}_*} E_1^{(1)} - E_1^{(2)} 
    \xrightarrow{\widetilde{\varphi}_*} E_2^{(1)} - E_2^{(2)} 
    \xrightarrow{\widetilde{\varphi}_*} \cdots
    \xrightarrow{\widetilde{\varphi}_*} E_{2s}^{(1)} - E_{2s}^{(2)}
    \xrightarrow{\widetilde{\varphi}_*} F_1^{(1)} - F_1^{(2)}
    , \quad &&(\text{length }3s+1)\\
    &F_1^{(2)} 
    \xrightarrow{\widetilde{\varphi}_*}  F_2^{(2)}
    \xrightarrow{\widetilde{\varphi}_*}  \cdots
    \xrightarrow{\widetilde{\varphi}_*}  F_{s+1}^{(2)}
    \xrightarrow{\widetilde{\varphi}_*}  H_2-E_1^{(1)} - E_{s+2}^{(1)} - G_2 && \\
    & \qquad \xrightarrow{\widetilde{\varphi}_*}  H_3-E_2^{(1)} - E_{s+3}^{(1)} - G_3 
    \xrightarrow{\widetilde{\varphi}_*}\cdots
    \xrightarrow{\widetilde{\varphi}_*}  H_s  - E_{s-1}^{(1)}-E_{2s}^{(1)}- G_s \xrightarrow{\widetilde{\varphi}_*} F_1^{(2)}, \quad &&(\text{length }2s), 
        \end{aligned}
\end{equation}
    as well as the following sequence of elements, which correspond to the open pattern in \cref{fig:openpatternexcdivq}, that are not periodic:
    \begin{equation} \label{eq:basisopen}
    \begin{aligned}
        &H_1- F_{s+1}^{(1)}-G_1 \xrightarrow{\widetilde{\varphi}_*} E_1^{(2)} \xrightarrow{\widetilde{\varphi}_*}\cdots \xrightarrow{\widetilde{\varphi}_*} E_{2s}^{(2)} \xrightarrow{\widetilde{\varphi}_*}H_{s+1}-F_1^{(1)}-G_{s+1}.
        &&(\text{length } 2s+2)  
    \end{aligned}
    \end{equation}
The matrix representing $\widetilde{\varphi}_*$ with respect to the basis formed by the $8s+4$ elements of the lists in \cref{eq:basiscyclic,eq:basisopen} is 
\begin{equation} \label{eq:pushforwardmatrixM}
M=\begin{pmatrix}
    C_{s+1} & 0 & 0 & 0  \\
    0 & C_{3s+1} & 0 &B_1 \\
    0 & 0 & C_{2s}& B_2 \\
    0 & 0 & 0 & A
\end{pmatrix},
\end{equation}
where $C_{\ell}$ is the $\ell \times \ell$ matrix of a cyclic permutation, $B_1, B_2$ are blocks of width $2s+2$ of the form
\begin{equation}
     B_1 = \begin{pmatrix}
          0 & \cdots      &0 &b_{1,1}\\
          \vdots & \ddots & \vdots \\
          0 & \cdots & 0 & b_{1,3s+1}
     \end{pmatrix}, \qquad 
     B_2 = \begin{pmatrix}
          0 & \cdots      &0 &b_{2,1}\\
          \vdots & \ddots & \vdots \\
          0 & \cdots & 0 & b_{2,2s}
     \end{pmatrix}, 
 \end{equation}
and
\begin{equation} \label{eq:explicitbs}
         b_{1,j} = \begin{cases}
             -1 & j=2,2s+1,\\
             +1 & j=s+1, 2s+3,\\
             0 & \text{ otherwise,}
         \end{cases} \qquad 
         b_{2,k} = \begin{cases}
             -1 & k=1,2, \\
             +1 & k=s+1,s+2,\\
             0 & \text{ otherwise.}
         \end{cases},
    \end{equation}
and $A$ is the square block of size $2s+2$ given by:
\begin{equation}
    A = \begin{pmatrix}
        0 &    &        &    & a_1  \\
        1 & 0  &        &    & a_2  \\
         & 1  & \ddots  &    & \vdots  \\ 
         &    &         &  0  & a_{2s+1}   \\
         &    &         &   1 & a_{2s+2}   \\         
    \end{pmatrix},
\end{equation}
with $a_1 = +1,  a_2=-1,  a_{s+1}=-1,  a_{s+3}=+1,  a_{2s+2}=+1$, and $a_k=0 \text{ otherwise}$.

The entries $a_1,\dots,a_{2s+2}$ can be read off from the expression for the last element in the basis modulo the periodic part: 
\begin{equation}
   \begin{aligned}
       \widetilde{\varphi}_*(H_{s+1}-F_1^{(1)}-G_{s+1}) &= H_{1}+ H_2 +H_{s+1}-E_{1}^{(1)} - E_1^{(2)}-E_s^{(1)} \\
       &\qquad -F_{1}^{(1)}- F_1^{(2)} -G_2- G_{s+1} - F_2^{(1)} - G_1 \\
       &= (H_1-F_{s+1}^{(1)}-G_1) - (E_1^{(2)}) - (E_s^{(2)}) + (E_{s+2}^{(2)}) \\
       &\qquad + (H_{s+1}-F_1^{(1)}-G_{s+1}) + \text{ periodic}.
   \end{aligned} 
\end{equation}

The block $A$ is in rational (Frobenius) normal form, so its minimal polynomial is 
\begin{equation}
    \begin{aligned}
        m_{A}(\lambda) &=  \lambda^{2s+2}- \sum_{k=1}^{2s+2}  a_k \lambda^{k-1}\\
        &= \lambda^{2s+2} - \lambda^{2s+1}- \lambda^{s+2} +  \lambda^{s}  + \lambda- 1  \\
        &=(\lambda-1)(\lambda^{s+1}-1)(\lambda^s-1) \\
        &= (\lambda-1)^3(\lambda^s+\lambda^{s-1}+\cdots+\lambda+1)(\lambda^{s-1}+\lambda^{s-2}+\cdots+\lambda+1),
    \end{aligned}
\end{equation}
and the characteristic polynomial of the matrix representing $\widetilde{\varphi}_*$ is 
 $$Q_{M} = (\lambda^{s+1} -1)(\lambda^{3s+1}-1)(\lambda^{2s}-1)m_{A}(\lambda).$$
Denoting the $+1$-eigenvector for the block $A$ as $v_1$, we have 
$$v_1^T=\begin{pmatrix}1&0&\cdots&0&-1&-1&0&\cdots&0&1\end{pmatrix},$$
with $-1$ occurring in the $s+1$st and $s+2$nd entries, and it is easily verified that (with slight abuse of notation) the vector $\begin{pmatrix}w_1&\cdots&w_{6s+2}&v_1^T\,\end{pmatrix}^T$ with
\begin{equation} 
         w_j = \begin{cases}
             -1 & j=3s+2, 3s+3, 4s+3, 5s+3 \text{ or } j\in[s+3,2s+1],\\
             -2 & j\in[4s+4,5s+2],\\
             ~~0 & \text{ otherwise,}
         \end{cases},
    \end{equation}
is a $+1$-eigenvector for $M$ that is linearly independent of the eigenvectors for the three cyclic blocks and that there are no other such eigenvectors. Hence we conclude that the Jordan form of $M$ has 3 blocks of size 1 and one of size 3, associated to the eigenvalue $1$. As all other eigenvalues are roots of unity with Jordan blocks of size 1, by \cref{cor:degreegrowth} we find that the degree growth of $\varphi$ is quadratic.

\end{proof}

\subsection*{Acknowledgments}

Part of this work was carried out while AD was visiting the Waseda Institute for Advanced Study (WIAS) from January-February 2026 as a WIAS Visiting Scholar and while AS was visiting Beijing Institute for Mathematical Sciences and Applications (BIMSA) in April 2026, support for which AS gratefully acknowledges.
AS's research was supported by the Japan Society for the Promotion of Science (JSPS) through KAKENHI grant \#24K22843.

\subsection*{Statement on AI use}
AS had access to ChatGPT for academic researchers. 
AI tools were used for proofreading, as well as routine computations such as reading off the entries $b_{i,j}$ from the matrices $B_1$ and $B_2$ in \cref{eq:pushforwardmatrixM} from the pushforward in \cref{prop:pushforwardqgen}. 
The birational map $\Omega : (\p^1)^{\times3}\dashrightarrow \p^3$ in \Cref{prop:3DQRT} was suggested by an AI tool as an alternative to one obtained independently, which established a similar result but with less neat computational details. 
AI tools were used for some literature search tasks, which led in particular to the authors becoming aware that the conserved quantities $I_n$ and $J_n$ in \eqref{eq:twoconservedquantitiesgeneral} appeared in \cite{Xen2018}.
The authors take responsibility for all mathematical content.

\appendix

\section{Pseudo-automorphisms and action on cohomology}   \label{sec:pseudoautoappendix}

In this appendix, we collect some definitions and notation related to blowups, modifications of birational maps to pseudo-automorphisms, and computing degree growth from their induced action on cohomology. 
More detailed accounts of the various parts can be found in, e.g., \cite{DO1988,BK2004, BCK2014, CT2019}.

\begin{convention}
    All varieties are defined over $\BC$, projective and smooth.
\end{convention}
\begin{definition}[pseudo-isomorphism; pseudo-automorphism]
    A birational map of varieties $$\psi : X \dashrightarrow Y$$ is a pseudo-isomorphism if it restricts to an isomorphism 
    $$\psi : X \setminus Z \rightarrow Y \setminus Z'$$ 
    where $Z\subset X$, $Z'\subset Y$ are closed subsets and  $\operatorname{codim}Z,\operatorname{codim}Z'\geq 2$.
    If $Y=X$, $\psi$ is a pseudo-automorphism.
\end{definition}

When $\operatorname{dim}X=2$, a pseudo-automorphism of $X$ is an automorphism.

\begin{lemma}[characterisation of a pseudo-automorphism]
    A birational self-map $\psi : X \dashrightarrow X$ is a pseudo-automorphism if for any irreducible subvariety  $D\subset X$ of codimension 1, $\psi$ induces a birational map $\psi :D\dashrightarrow D'$, where $D'\subset X$ is another irreducible subvariety of codimension 1, and similarly for $\psi^{-1}$.
\end{lemma}
\begin{proof}
    As $D$ is of codimension 1, it cannot be contained in the indeterminate locus $\operatorname{Ind}\psi$ of $\psi$. 
    Then the restriction of $\psi$ to $D$ being birational means that it restricts to an isomorphism between open subsets of $D$ and $D'$, the complements of which must be codimension $\geq 1$ in $D$ and $D'$ respectively, so codimension $\geq 2$ in $X$.
\end{proof}

\begin{definition}[conventions for blowup charts] \label{def:blowupandchartscodim}

    Let $X$ be  variety of dimension $N$, with local affine chart $\mathcal{U}\cong \mathbb{A}^N$ with coordinates $(x_1,\dots,x_N)$. 
    \begin{description}
        \item[blowup along centre of codimension 2]
        Consider a smooth subvariety $Y\subset X$ of codimension 2 given locally in the coordinates
    $(x_1,\dots,x_N)$ by
    $$ Y \cap \mathcal{U} : \{f_1(x_1,\dots,x_N) =0, f_2(x_1,\dots,x_N)=0\}, $$
    such that $f_1$ and $f_2$ can be used as local coordinates in place of $x_{1}, x_{2}$, after reordering indices in $x_1,\dots,x_N$ if necessary. 
    Given an atlas of local charts for $X$, the blowup $\pi: \operatorname{Bl}_Y X \to X$ has an atlas formed of the pullbacks by $\pi$ of the charts for $X$, with any chart $\mathcal{U}$ that intersects $Y$ as above replaced by the two charts $\mathcal{V}^{(1)}$ and $\mathcal{V}^{(2)}$ defined by 
    \begin{equation}
        \begin{aligned}
            &
            \begin{gathered}
                \mathcal{V}^{(1)} \cong \BA^N_{(u,v,x_3,\dots,x_N)}, \\
                \pi|_{\mathcal{V}^{(1)}} : (u,v,x_3,\dots,x_N) \mapsto \left(f_1, f_2,x_3,\dots,x_N \right)=(u v ,v,x_3,\dots,x_N), 
            \end{gathered}\\
            &
            \begin{gathered}
                \mathcal{V}^{(2)} \cong \BA^N_{(U,V,x_3,\dots,x_N)}, \\
                \pi|_{\mathcal{V}^{(2)}} : (U,V,x_3,\dots,x_N) \mapsto \left(f_1, f_2,x_3\dots,x_N \right)=(V ,U V ,x_3,\dots,x_N).
            \end{gathered}
        \end{aligned}
    \end{equation} 
    We sometimes abuse notation and write the relation between coordinates under $\pi$ using equalities, so the coordinates $u,v$ are specified by
    \begin{equation}
        u = \tfrac{f_1(x_1,\dots,x_N)}{f_2(x_1,\dots,x_N)}, \quad v=f_2(x_1,\dots,x_N),
    \end{equation}
                and similarly the coordinates $U,V$ are specified by 
    \begin{equation}
        U = \tfrac{f_2(x_1,\dots,x_N)}{f_1(x_1,\dots,x_N)}, \quad V=f_1(x_1,\dots,x_N).
    \end{equation}
    \item[blowup along centre of codimension 3]
        Consider a smooth subvariety $Z\subset X$ of codimension 3 given locally in a chart $\mathcal{U}$ with coordinates
    $(x_1,\dots,x_N)$ by
    $$ Z \cap \mathcal{U} : \{f_1(x_1,\dots,x_N) =0, f_2(x_1,\dots,x_N)=0, f_3(x_1,\dots,x_N)=0\}, $$
    such that $f_1$, $f_2$, $f_3$ can be used as local coordinates in place of $x_{1}, x_{2}, x_3$, after reordering indices in $x_1,\dots,x_N$ if necessary. 
    Given an atlas of local charts for $X$, the blowup $\pi: \operatorname{Bl}_Z X \to X$ has an atlas formed of the pullbacks by $\pi$ of the charts for $X$, with any chart $\mathcal{U}$ that intersects $Z$ as above replaced by the three charts $\mathcal{V}^{(1)}$, $\mathcal{V}^{(2)}$ and $\mathcal{V}^{(3)}$ defined by 
    \begin{equation}
        \begin{aligned}
            &
            \begin{gathered}
                \mathcal{V}^{(1)} \cong \BA^N_{(r_1,s_1,t_1,x_4,\dots,x_N)}, \\
                \pi|_{\mathcal{V}^{(1)}} : (r_1,s_1,t_1,x_4,\dots,x_N) \mapsto \left(f_1, f_2,f_3,x_4,\dots,x_N \right)=(r_1 t_1 ,s_1 t_1, t_1,x_4,\dots,x_N), 
            \end{gathered}\\
            &
            \begin{gathered}
                \mathcal{V}^{(2)} \cong \BA^N_{(r_2,s_2,t_2,x_4,\dots,x_N)}, \\
                \pi|_{\mathcal{V}^{(2)}} : (r_2,s_2,t_2,x_4,\dots,x_N) \mapsto \left(f_1, f_2,f_3,x_4\dots,x_N \right)=(r_2 t_2 ,t_2,s_2 t_2,x_4,\dots,x_N), 
            \end{gathered}\\
            &
            \begin{gathered}
                \mathcal{V}^{(3)} \cong \BA^N_{(r_3,s_3,t_3,x_4,\dots,x_N)}, \\
                \pi|_{\mathcal{V}^{(3)}} : (r_3,s_3,t_3,x_4,\dots,x_N) \mapsto \left(f_1, f_2,f_3,x_4\dots,x_N \right)=(t_3 ,r_3 t_3, s_3t_3,x_4,\dots,x_N).
            \end{gathered}\\
        \end{aligned}
    \end{equation} 
    Writing the relations between coordinates under $\pi$ using equalities, we have 
    \begin{equation}
        \begin{aligned}
            &r_1 = \frac{f_1(x_1,\dots,x_N)}{f_3(x_1,\dots,x_N)},&&s_1= \frac{f_2(x_1,\dots,x_N)}{f_3(x_1,\dots,x_N)},&&t_1 = f_3(x_1,\dots,x_N),\\
            &r_2 = \frac{f_1(x_1,\dots,x_N)}{f_2(x_1,\dots,x_N)},&&s_2= \frac{f_3(x_1,\dots,x_N)}{f_2(x_1,\dots,x_N)},&&t_2 = f_2(x_1,\dots,x_N),\\
            &r_3 = \frac{f_2(x_1,\dots,x_N)}{f_1(x_1,\dots,x_N)},&&s_3= \frac{f_3(x_1,\dots,x_N)}{f_1(x_1,\dots,x_N)},&&t_3 = f_1(x_1,\dots,x_N).
        \end{aligned}
    \end{equation}
    \end{description}

\end{definition}

\begin{lemma}[changing order of blowups leads to pseudo-isomorphic varieties] \label{lem:orderofblowups}
    Let $Y$ be a variety of dimension $N$ and let \(V_1,\ldots,V_m\subset Y\) be distinct smooth irreducible subvarieties, none of which contains another. 
    Blow up successively along \(V_1,\ldots,V_m\), first along $V_1$ and then the successive strict transforms of $V_2,\dots,V_m$, assuming that every successive strict transform used as a blow-up centre is smooth, and denote the resulting  $N$-fold by $X$.
Then change the order to \(V_{\sigma(1)},\ldots,V_{\sigma(m)}\) for some permutation $\sigma\in\mathfrak{S}_m$ and perform the same procedure with the same assumptions, denoting the resulting variety by $X'$. 
Then the natural birational map $X\dashrightarrow X'$ is a pseudo-isomorphism.
\end{lemma}
\begin{proof}
    This follows from the same argument as \cite[Prop. 2.2]{Bla2013}, see also related discussion in \cite{BK2008,CT2019}.
\end{proof}

    For a smooth rational variety $X$, the Picard group $\Pic(X)$ is the group of line bundles up to isomorphism, or equivalently the group of divisors modulo linear equivalence.
    Since $X$ is rational, this is isomorphic via the first Chern class $c_1$ to $H^2(X,\BZ)$.
    If 
    $ \pi=\pi_{1} \circ \cdots \circ \pi_{n} : X \to Y,$
    is a sequence of blowup projections each with centre being a smooth irreducible subvariety of codimension at least 2, then
    $$ \Pic(X) \cong \Pic(Y) \oplus \bigoplus_{j=1}^{n} \BZ E_j,$$
    where $E_j$ is the class of the exceptional divisor of $\pi_j$, pulled back under $\pi_{j+1}\circ \cdots \circ \pi_{n}$.
    In particular, for $\pi : X \to (\p^1)^{\times N}$ obtained from $(\p^1)^{\times N}$ by a sequence of $n$ blowups along smooth subvarieties,
    $$ \Pic(X)\cong H^2(X,\BZ) \cong \bigoplus_{i=1}^{N} \BZ H_i \oplus \bigoplus_{j=1}^{n} \BZ E_j,$$
    where $H_i$ is the class of the pullback under $\pi$ of a fibre of the projection $\rho_i : (\p^1)^{\times N}\to \p^1$, $(x_1,\dots,x_N)\mapsto x_i$ onto the $i$-th factor. 
    We choose generators
\[
H_2(X,\BZ)
\cong
\bigoplus_{k=1}^{N}\BZ h_k
\oplus
\bigoplus_{\ell=1}^{n}\BZ e_\ell
\]
dual to the above divisor classes defined using the intersection pairing  $\langle \,\,,\,\rangle : H^2(X,\BZ)\times H_2(X,\BZ) \to \BZ$ by
    $$ \langle H_i, h_j\rangle = \delta_{i,j}, \quad \langle E_k, e_{\ell}\rangle=- \delta_{k,\ell}, \qquad \langle H_i,e_{\ell}\rangle=\langle E_k,h_j\rangle=0.$$

\begin{lemma}[induced action of a pseudo-automorphism on $H^2(X,\BZ)$ ] \label{lem:pushforward}
    A pseudo-automorphism $\psi : X \dashrightarrow X$ induces a $\BZ$-module automorphism of $H^2(X,\BZ)$ via pushforward of divisors.
\end{lemma}
\begin{proof}
    Let $\psi$ restrict to an isomorphism $\psi : X\setminus Z \to X\setminus Z'$, where $\operatorname{codim}Z, \operatorname{codim}Z' \geq 2 $.  
    For a prime divisor $D$ on $X$, the fact that $\operatorname{codim}Z>1$ means that $D\setminus Z$ is dense in $D$ and $\psi(D\setminus Z)$ is an irreducible codimension one subvariety of $X\setminus Z'$, which determines a unique prime divisor as its closure.
    Then the action of $\psi_*$ on $D$ is given by $\psi_*(D) = \overline{ \psi(D\setminus Z) }.$ 
    The action descends to $\Pic(X)$ via the usual line bundle/divisor correspondence.
\end{proof}
\begin{definition}[degree growth] \label{def:degreegrowth}
    Let $\varphi : (\p^1)^{\times N} \dashrightarrow (\p^1)^{\times N}$ be birational.
Letting the iterates of $\varphi$ in inhomogeneous coordinates $(x_1,\dots,x_N)$ for $(\p^1)^{\times N}$ be 
    $$\varphi^n : (x_1,\dots,x_N)\mapsto \left(f_{n,1}(x_1,\dots,x_N),\dots, f_{n,N}(x_1,\dots,x_N) \right),$$
    where $f_{n,i}\in\BC(x_1,\dots,x_N)$ for $i=1,\dots,N$.
    The degree of the $n$-th iterate of $\varphi$ is defined to be 
    $$ d_n = \operatorname{deg} \varphi^n := \max_{i,j=1,\dots,N} \operatorname{deg}_{x_j}(f_{n,i}).$$
    In case the limit 
    $$\epsilon = \lim_{n\to \infty} \frac{1}{n}\log d_n$$
    exists, this is called the algebraic entropy of $\varphi$ \cite{BV1999}.
    If $\varepsilon >0$, we say that $\varphi$ has exponential degree growth.
    If $d_n\sim C n^k$ as $n\to \infty$ for some $k\in \BZ_{\geq1}, C>0$, then we say $\varphi$ has polynomial degree growth, and quadratic degree growth if $k=2$.
\end{definition}
\begin{lemma}[degree growth from action on cohomology of a pseudo-automorphism] \label{lem:degreegrowthfrompushforward}
     Suppose that $\varphi : (\p^1)^{\times N} \dashrightarrow (\p^1)^{\times N}$ admits a modification by blowups to a pseudo-automorphism, i.e. there exists a projective variety $X$ and birational morphism $\pi : X \to (\p^1)^{\times N}$ composed of a sequence of blowups along smooth subvarieties, with exceptional divisors $E_1,\dots,E_r$, such that the lift $\widetilde{\varphi}:X\dashrightarrow X$ of $\varphi$ is a pseudo-automorphism.
    Then letting the iterates of $\varphi$ in inhomogeneous coordinates be as in \cref{def:degreegrowth}, we have 
    $$ \deg_{x_j} (f_{n,i}) = \langle (\widetilde{\varphi}^*)^n(H_i) , h_j \rangle = \langle (\widetilde{\varphi}_*)^{-n} , h_j \rangle,$$
    which is the coefficient of $H_j$ in $(\widetilde{\varphi}^*)^n(H_i)$. 
\end{lemma}
\begin{proof}
    Analogous to the case when $N=2$, see \cite{Tak2001}. 
\end{proof}
\begin{remark}
    Degree growth can also be formulated for a birational self-map of $\p^N$, and a more general definition of algebraic entropy can be made for birational self-maps of varieties, which is a birational invariant. 
\end{remark}
\begin{remark} 
    The equality $\deg_{x_j} (f_{n,i}) = \langle (\widetilde{\varphi}^*)^n(H_i) , h_j \rangle $ from \Cref{lem:degreegrowthfrompushforward} holds in the more general situation when the modification $\widetilde{\varphi}$ is an algebraically stable map, i.e. $(\widetilde{\varphi}^n)^* = (\widetilde{\varphi}^*)^n$ on $H^2(X,\BZ)$. 
\end{remark}
For $\varphi$ with modification to a pseudo-automorphism as in \cref{lem:degreegrowthfrompushforward}, we have the following two corollaries.
\begin{corollary}\label{cor:entropyvanishing}
     If the matrix representing $\widetilde{\varphi}_*$ has spectral radius one, then the algebraic entropy of $\varphi$ vanishes, $\epsilon=0$.
\end{corollary}

\begin{corollary}\label{cor:degreegrowth}
Suppose that the matrix representing $\widetilde{\varphi}_*$
has spectral radius one and that every Jordan block associated
with an eigenvalue different from $1$ has size one.
If the largest Jordan block associated with the eigenvalue $1$
has size $r$, then
$    d_n\sim C n^{r-1}$, $C>0$, as $n\to \infty$.
\end{corollary}

\bibliographystyle{amsalpha}

\providecommand{\bysame}{\leavevmode\hbox to3em{\hrulefill}\thinspace}

\end{document}